\documentclass{article}

\usepackage{amsmath}
\usepackage{amssymb}
\usepackage{amsthm}
\usepackage{mathtools}
\usepackage{enumitem}
\usepackage{tikz}

\usepackage{xcolor}
\usepackage[colorlinks]{hyperref}

\theoremstyle{plain}
\newtheorem{theorem}{Theorem}[section]
\newtheorem{lemma}[theorem]{Lemma}
\newtheorem{proposition}[theorem]{Proposition}
\newtheorem{maintheorem}{Theorem}

\theoremstyle{definition}
\newtheorem{definition}[theorem]{Definition}
\newtheorem{example}[theorem]{Example}

\numberwithin{equation}{section}
\setlist[enumerate,1]{label=\textup{(\alph*)}, ref=\textup{(\alph*)}}

\newcommand{\cE}{\mathcal{E}}
\newcommand{\cF}{\mathcal{F}}
\newcommand{\cN}{\mathcal{N}}
\newcommand{\cS}{\mathcal{S}}
\newcommand{\cV}{\mathcal{V}}
\newcommand{\cX}{\mathcal{X}}

\newcommand{\RR}{\mathbb{R}}
\newcommand{\T}{\top}
\newcommand{\cbar}{\bar{c}}
\newcommand{\sigmin}{\sigma_{\min}}

\newcommand{\cube}{\square}
\newcommand{\cross}{\Diamond}

\newcommand{\leby}[1]{\overset{\text{#1}}{\le}}
\newcommand{\lebyusing}[2]{\underset{\text{#2}}{\overset{\text{#1}}{\le}}}

\DeclareMathOperator{\conv}{conv}
\DeclareMathOperator{\coord}{coord}
\DeclareMathOperator{\gap}{gap}
\DeclareMathOperator{\pr}{pr}
\DeclareMathOperator{\sgn}{sgn}
\DeclareMathOperator{\skel}{skel}
\DeclareMathOperator{\step}{step}
\DeclareMathOperator{\tr}{tr}
\DeclareMathOperator{\wdth}{width}

\title{Polytope skeletons and Nieuwland constants}
\author{
  Ziqing Xiang \thanks{Email: \texttt{xiangzq@sustech.edu.cn}}
  \quad and \quad
  Rui Yao \thanks{Email: \texttt{12410608@mail.sustech.edu.cn}} \\
  Southern University of Science and Technology \\
}
\date{}

\begin{document}

\maketitle

\begin{abstract}
The Nieuwland constant of a convex body $P$ is the supremum of the numbers $c$ such that a copy of $cP$ can pass through a straight hole bored in $P$. The key difficulty in determining it is that the convex hulls that describe the shadows of a polytope change with the direction of the hole. In this paper, we develop a method for determining the Nieuwland constant without convex hull calculations, based on the new concept of polytope skeletons. Moreover, we obtain the Nieuwland constants of $n$-dimensional cubes, $n$-dimensional cross-polytopes and $3$-dimensional uniform prisms.
\end{abstract}

\section{Introduction} \label{sec:intro}

For two convex bodies $P$ and $Q$ in $\RR^n$, the \emph{Nieuwland constant} $\cN(P, Q)$ is the supremum of the real numbers $c$ such that a copy of $cP$ can ``pass through'' a straight hole in $Q$. The precise definition is given in Section~\ref{subsec:nieuwland}, and we write $\cN(P) := \cN(P, P)$.

The body $P$ has the \emph{Rupert property}, or is \emph{Rupert}, if $\cN(P) > 1$, that is, if a copy of $P$ that is larger than $P$ can pass through a hole in $P$. The property is named after Prince Rupert of the Rhine, and a proof that the cube is Rupert was given by Wallis~\cite{Wallis1693} in 1693, with a hole that is parallel to a space diagonal of the cube. About a century later, Nieuwland found a larger hole in a different direction, which shows that the Nieuwland constant of the cube is at least $\frac34\sqrt2$. His solution was published by his teacher van Swinden~\cite{Swinden1816} in 1816, and the constant $\cN(P, Q)$ is named after Nieuwland. The number $\frac34\sqrt2$ is the side length of the largest square contained in the unit cube~\cite{JerrardWetzel2004}, and Bezdek--Guan--Hujter--Jo\'os~\cite{BGHJ2021} proved in 2021 that it is the Nieuwland constant of the cube.

The Rupert property has also been studied for whole families of polyhedra. All five Platonic solids are Rupert~\cite{Scriba1968, Jerrard2017}, as are ten of the thirteen Archimedean solids~\cite{Chai2018, Hoffmann2019, Lavau2019, SteiningerYurkevich2023}, eleven of the thirteen Catalan solids~\cite{SteiningerYurkevich2023, Fredriksson2024} and eighty-seven of the ninety-two Johnson solids~\cite{SteiningerYurkevich2023, Fredriksson2024}. In the other direction, Steininger--Yurkevich~\cite{SteiningerYurkevich2025} constructed in 2025 the first convex polyhedron that is not Rupert. Recently, Hervay~\cite{Hervay2026} gave Lean proofs of the Nieuwland constants of $175$ polyhedra, among them all Platonic, Archimedean, Catalan and Johnson solids.

In higher dimensions, where much less is known, Maehara--Tokushige~\cite{MaeharaTokushige2010} showed in 2010 that the $n$-dimensional regular simplex is Rupert for every $n \ge 3$. Huber--Shultz--Wetzel~\cite{HSW2018} proved the same for the $n$-dimensional cube in 2018, and Tonpho--Wichiramala~\cite{TonphoWichiramala2024} for the $n$-dimensional cross-polytope in 2024. Huber--Shultz--Wetzel also conjectured that the Nieuwland constant of the $n$-dimensional cube is the side length of the largest $(n-1)$-dimensional cube contained in the $n$-dimensional unit cube.

The key difficulty in calculating the Nieuwland constant is that the \emph{shadow} of a polytope, that is, its orthogonal projection onto a hyperplane, can vary dramatically with the position of the polytope. We overcome this difficulty by introducing \emph{polytope skeletons}, which are ``polytopes'' that may have vertices and faces inside their own convex hull. As described in detail in Section~\ref{sec:method}, this concept leads to a linear program for the Nieuwland constant, which has the same form in every position and does not involve any convex hull.

With this method, we obtain the Nieuwland constants of $n$-dimensional cubes, $n$-dimensional cross-polytopes and $3$-dimensional uniform prisms.

\begin{maintheorem} \label{thm:A}
Consider the infinite sequence of functions $T_0, T_1, T_2, \dots$ of a real variable $c \ge 1$ given by
\[
T_0(c) := 0
\qquad \text{and} \qquad
T_{i+1}(c) := \frac{2cT_i(c) + (c^2 - T_i^2(c))\sqrt{c^2 + T_i^2(c) - 1}}{c^2 + T_i^2(c)} .
\]
Let $n \ge 2$ be a natural number, and let $f_n$ be the smallest real number $c > 1$ such that $T_{n-1}(c) = 1$, which is well-defined by Lemma~\ref{lem:fn}. Then,
\[
\cN(\text{$n$-dimensional cube}) = \cN(\text{$n$-dimensional cross-polytope}) = f_n .
\]
\end{maintheorem}

The proof of Theorem~\ref{thm:A} is given in Section~\ref{sec:cubes}. By Theorem~\ref{thm:largest}, the number $f_n$ is also the side length of the largest $(n-1)$-dimensional cube contained in the $n$-dimensional unit cube, which confirms the conjecture of Huber--Shultz--Wetzel~\cite{HSW2018}. The case $n = 3$, in which $f_3 = \frac34\sqrt2$, was settled by Bezdek--Guan--Hujter--Jo\'os~\cite{BGHJ2021} for the cube, and by Satheeskumar--Benoit~\cite{Satheeskumar2026} and Steininger--Yurkevich~\cite{SteiningerYurkevich2026} in 2026 for the octahedron. It is possible to analyze the asymptotic behavior of $f_n$, and to show that $f_n = 1 + (49.69147\ldots + o(1)) \cdot 9^{-n}$ as $n \to \infty$.

Our second result concerns uniform prisms, that is, right prisms over regular polygons whose lateral faces are squares.

\begin{maintheorem} \label{thm:B}
Let $q \ge 12$ be a natural number. Then,
\[
\begin{aligned}
&\cN(\text{uniform prism over the regular $q$-gon}) \\
&\qquad =
\begin{cases}
1 + \dfrac{\sin\varphi \tan\varphi \cos2\varphi}{\cos\varphi + \sqrt{1 - 4\sin^4\varphi}} & \text{if $q$ is even}, \\[4ex]
\dfrac{1 + \cos\varphi \sin\omega}{\cos\varphi + \sin\omega} & \text{if $q$ is odd},
\end{cases}
\end{aligned}
\]
where $\varphi := \frac{\pi}{q}$ if $q$ is even and $\varphi := \frac{\pi}{2q}$ if $q$ is odd, and $\omega$ is the acute angle with $\tan\omega = \tan\varphi + \tan2\varphi$.
\end{maintheorem}

The proof of Theorem~\ref{thm:B} is given in Section~\ref{sec:prisms}. For $q \le 11$, the Nieuwland constants of uniform prisms were obtained by Hervay~\cite{Hervay2026}. As $q \to \infty$, the Nieuwland constant of the uniform prism over the regular $q$-gon is $1 + (\frac{\pi^2}{2} + o(1)) \cdot q^{-2}$ if $q$ runs through the even numbers, and $1 + (\frac{\pi^2}{8} + o(1)) \cdot q^{-2}$ if $q$ runs through the odd numbers.

\subsection{Organization of the paper}

Section~\ref{sec:method} develops the method of calculating Nieuwland constants without convex hulls. We give the precise definition of the Nieuwland constant, we introduce polytope skeletons, and we derive a linear program from them. Section~\ref{sec:cubes} applies this method to cubes and cross-polytopes, and proves Theorem~\ref{thm:A} and the conjecture of Huber--Shultz--Wetzel. Section~\ref{sec:prisms} applies this method to uniform prisms over regular $q$-gons, and proves Theorem~\ref{thm:B}.

\subsection*{Notation}

The following standard notation is used throughout the paper. Vectors in $\RR^n$ are regarded as column vectors, and $e_1, \dots, e_n$ denotes the standard basis of $\RR^n$. For $x = (x_1, \dots, x_n)$ and $y = (y_1, \dots, y_n)$ in $\RR^n$, let $\langle x, y \rangle := x_1y_1 + \dots + x_ny_n$, $\lVert x \rVert_1 := \lvert x_1 \rvert + \dots + \lvert x_n \rvert$ and $\lVert x \rVert_2 := \sqrt{\langle x, x \rangle}$ be the inner product, the \emph{$\ell_1$-norm} and the \emph{Euclidean norm}. The transpose of a matrix $A$ is denoted by $A^\T$, the trace of a square matrix $A$ by $\tr(A)$, and the identity matrix of the appropriate order by $I$. The convex hull of a set $K \subseteq \RR^n$ is denoted by $\conv K$, and $SO(n)$ is the group of all rotations of $\RR^n$ about the origin.

\section[Calculating Nieuwland constants without convex hulls]{Calculating Nieuwland constants \\ without convex hulls} \label{sec:method}

The calculation of a Nieuwland constant is a comparison of shadows. If a copy of a polytope $P$ can be moved through a straight hole in a polytope $Q$, then the shadow of the copy in the direction of the hole is contained in the shadow of $Q$. The shadow of $Q$ is the convex hull of the shadows of its vertices, and the difficult step is to decide which of these points lie on the boundary of the convex hull, because the answer depends on the direction of the hole. A direct calculation therefore has to treat all combinatorial types of the shadows separately. With the help of a computer, this is possible for a single polytope, but not for an infinite family of polytopes of unbounded dimension or with an unbounded number of vertices.

The idea of polytope skeletons is to avoid this decision. Consider first a polytope $Q$ in $\RR^3$, whose boundary consists of polygons. Before $Q$ is projected, we remove its interior and the interiors of these polygons, so that only the vertices and edges of $Q$ remain. They form the $1$-skeleton of $Q$, and the shadow of the $1$-skeleton is called a polytope skeleton. It is similar to a polygon, but since all interiors have been removed, some of its vertices and edges may lie inside its own convex hull. The polytope skeleton contains the boundary of the shadow of $Q$. Since all vertices and edges of $Q$ are kept, it is not necessary to decide which of their shadows lie on this boundary.

The skeleton determines the size of the largest copy of $P$ in the following way. Choose an interior point of $P$ as a reference point, so that every copy of $P$ has a reference point as well. If a copy is enlarged while its reference point is fixed, then the shadows of its vertices move along rays that start at the shadow of the reference point. The largest possible copy is reached when the first of these shadows arrives at the boundary of the shadow of $Q$. A ray may intersect several edges of the skeleton, and it leaves the shadow of $Q$ at the last point of intersection. Hence, for every location of the reference point, the size of the largest copy is determined by the points of intersection of rays and edges, which are given by explicit formulas, and no convex hull is needed. For a polytope $Q$ in $\RR^n$, the $1$-skeleton is replaced by the $(n-2)$-skeleton, which is the union of all faces of $Q$ of dimension $n - 2$. In general, the shadows of these faces have codimension $1$ in the hyperplane that contains the shadow of $Q$.

The last point of intersection can also be found without considering any edges or faces. A point of a ray belongs to the shadow of $Q$ if and only if it is the shadow of some point of $Q$. Hence, we can search simultaneously for the size of the copy, for the location of its reference point, and for one point of $Q$ for every ray. All conditions on these unknowns can be written as linear inequalities, so that the maximization of the size of the copy is a linear program. The form of this linear program does not depend on the orientation of the copy or on the direction of the hole, which is essential for infinite families of polytopes. A feasible solution for one orientation and one direction yields a lower bound for the Nieuwland constant, and feasible solutions of the dual program for all orientations and directions yield an upper bound. For a family of polytopes, both kinds of solutions can be given by formulas that are valid for all its members.

The rest of this section makes these ideas precise. In Section~\ref{subsec:nieuwland}, the Nieuwland constant is defined as the maximum of a function of two parameters, which describe the orientation of the copy of $P$ and the direction of the hole. This function is described by polytope skeletons in Section~\ref{subsec:skeletons}, and the linear program is derived from this description in Section~\ref{subsec:lp}. The main result is Theorem~\ref{thm:lp}, which states the linear program and its dual, and both are used in the proofs of Theorems~\ref{thm:A} and~\ref{thm:B}.

\subsection{The Nieuwland constant} \label{subsec:nieuwland}

A \emph{convex body} is a compact convex set with nonempty interior. Let $P$ and $Q$ be convex bodies in $\RR^n$ with $n \ge 2$. For a unit vector $t \in \RR^n$, let $t^\perp$ be the hyperplane through the origin orthogonal to $t$, and let $\pi_t$ be the orthogonal projection of $\RR^n$ onto $t^\perp$. The \emph{shadow} of a set $K \subseteq \RR^n$ in the direction $t$ is its image $\pi_t(K)$.

A copy of $cP$ has the form $c\,gP + x$ with a rotation $g \in SO(n)$ and a vector $x \in \RR^n$. If this copy can be moved through a straight hole in $Q$ in the direction $t$, then its shadow in this direction is contained in the shadow of $Q$. Therefore, for given $g$ and $t$, the largest possible value of $c$ depends only on the shadows $\pi_t(gP)$ and $\pi_t(Q)$, which leads to the following definition.

\begin{definition} \label{def:N}
For a rotation $g \in SO(n)$ and a unit vector $t \in \RR^n$, we define
\[
\cN_{P,Q}(g, t) := \max\bigl\{c \ge 0 : c\,\pi_t(gP) + z \subseteq \pi_t(Q) \text{ for some } z \in t^\perp\bigr\} .
\]
The function $\cN_{P,Q}$ is called the \emph{Nieuwland function} of $P$ and $Q$. The \emph{Nieuwland constant} $\cN(P, Q)$ is the maximum of $\cN_{P,Q}(g, t)$ over all $g$ and $t$. In the case $Q = P$, we also call $\cN_{P,P}$ the Nieuwland function of $P$, and write $\cN(P) := \cN(P, P)$.
\end{definition}

A pair $(g, t)$ as in Definition~\ref{def:N} is called a \emph{position}, since it describes the orientation of the copy of $P$ and the direction of the hole in $Q$.

The maximum in the definition of $\cN_{P,Q}(g, t)$ exists, because the set of all pairs $(c, z)$ with the given property is nonempty and compact. Since the shadows are convex, such a vector $z$ exists for a number $c \ge 0$ if and only if $c \le \cN_{P,Q}(g, t)$. The maximum in the definition of $\cN(P, Q)$ exists as well, because the Nieuwland function is continuous and the set of all positions is compact. Moreover, $\cN(P)$ does not change if $P$ is replaced by a similar convex body, and $\cN(P) \ge 1$ because $g$ can be the identity.

\subsection{Polytope skeletons} \label{subsec:skeletons}

Let $Q \subseteq \RR^n$ be a polytope with nonempty interior, and let $\cV(Q)$ be the set of its vertices. The boundary of $Q$ is the union of its \emph{facets}, which are polytopes of dimension $n - 1$. The intersections of two facets that have dimension $n - 2$ are called the \emph{ridges} of $Q$. For $n = 3$, the facets are polygons, and the ridges are the edges of $Q$. If the interior of $Q$ and the relative interiors of its facets are removed, then the union of the ridges remains, which is called the \emph{$(n-2)$-skeleton} of $Q$.

In general, the shadow of a ridge of $Q$ in the direction of a unit vector $t$ has codimension $1$ in the hyperplane $t^\perp$. Hence, the shadow of the $(n-2)$-skeleton is a ``polytope'' without interior, whose vertices and faces are the shadows of the vertices and ridges of $Q$, and some of them may lie inside its own convex hull. The following definition makes this notion precise.

\begin{definition} \label{def:skeleton}
A \emph{polytope skeleton} $\cS$ in a Euclidean space of dimension $k \ge 1$ consists of a finite set $\cV(\cS)$ of points, called the \emph{vertices} of $\cS$, and a finite set $\cF(\cS)$ of convex hulls of subsets of $\cV(\cS)$, called the \emph{faces} of $\cS$. The convex hull of $\cV(\cS)$ has dimension $k$, every face has codimension at least $1$, and the faces cover the boundary of the convex hull of $\cV(\cS)$.
\end{definition}

For $k = 2$, the faces of a polytope skeleton are points and segments, which cover the boundary of a polygon and may also lie inside this polygon. The polytope skeletons in this paper are the shadows of the $(n-2)$-skeletons of polytopes, which is the reason for their name.

\begin{figure}[ht]
\centering
\begin{tikzpicture}[scale=1.35]
\coordinate (v0) at (0.771,0.805);
\coordinate (v1) at (-0.771,-0.805);
\coordinate (v2) at (-1.402,0.443);
\coordinate (v3) at (1.402,-0.443);
\coordinate (v4) at (0.000,-1.310);
\coordinate (v5) at (0.000,1.310);
\draw[gray] (v0) -- (v2) -- (v4) -- cycle;
\draw[gray] (v1) -- (v3) -- (v5) -- cycle;
\draw[thick] (v0) -- (v5) -- (v2) -- (v1) -- (v4) -- (v3) -- cycle;
\draw[dashed] (1.366,1.538) -- (-1.791,1.012);
\draw[->] (0,0) -- (-1.240,1.377);
\fill (0,0) circle (1.2pt) node[below right] {$z$};
\fill[gray] (-0.340,0.378) circle (1.2pt);
\fill[gray] (-0.529,0.588) circle (1.2pt);
\fill (-0.758,0.841) circle (1.6pt);
\draw (-1.026,1.139) circle (1.6pt);
\end{tikzpicture}
\caption{The polytope skeleton $\skel_t(Q)$ of an octahedron $Q$ in a direction $t$. The thick hexagon is the boundary of $\pi_t(Q)$, and the six gray segments are the remaining faces of $\skel_t(Q)$, which pass through the interior of $\pi_t(Q)$. The ray from $z$ intersects two of them (gray dots) before it leaves $\pi_t(Q)$ (black dot). The dashed line is a supporting line of $\pi_t(Q)$, which the ray intersects outside $\pi_t(Q)$ (circle).}
\label{fig:octahedron}
\end{figure}
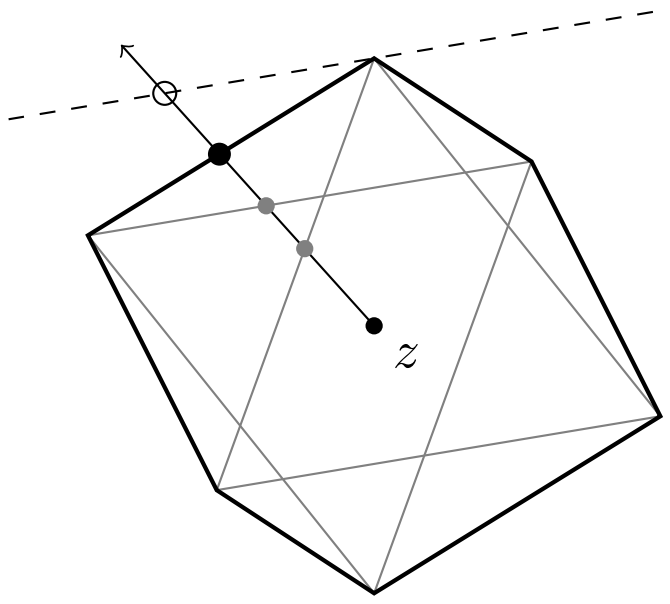

\begin{example} \label{ex:skeleton}
Let $Q \subseteq \RR^n$ be a polytope with nonempty interior, and let $t \in \RR^n$ be a unit vector. The shadows of the vertices and ridges of $Q$ in the direction $t$ are the vertices and faces of a polytope skeleton in $t^\perp$, which is denoted by $\skel_t(Q)$. The union of its faces is the shadow of the $(n-2)$-skeleton of $Q$, and the convex hull of its vertices is $\pi_t(Q)$. Faces of codimension larger than $1$ occur if $t$ is parallel to a ridge of $Q$. Figure~\ref{fig:octahedron} shows the polytope skeleton $\skel_t(Q)$ of an octahedron $Q$.
\end{example}

The following proposition describes the Nieuwland function by means of the rays explained at the beginning of this section. The origin is used as the reference point of $P$, and $z$ is the shadow of the reference point of the copy.

\begin{proposition} \label{prop:skeleton}
Let $P, Q \subseteq \RR^n$ be polytopes with nonempty interior, suppose that $0$ is an interior point of $P$, and let $(g, t)$ be a position. Then,
\[
\cN_{P,Q}(g, t) = \max_z \, \min_v \, \max_F \, \max\bigl\{c \ge 0 : z + c\,\pi_t(gv) \in F\bigr\} ,
\]
where $z$ runs over the interior points of $\pi_t(Q)$ relative to $t^\perp$, $v$ runs over the elements of $\cV(P)$ with $\pi_t(gv) \ne 0$, and $F$ runs over the elements of $\cF(\skel_t(Q))$ that intersect the ray from $z$ in the direction $\pi_t(gv)$.
\end{proposition}

\begin{proof}
Let $z$ be an interior point of $\pi_t(Q)$ relative to $t^\perp$. Since $\pi_t(Q)$ is convex, the set $c\,\pi_t(gP) + z$ is contained in $\pi_t(Q)$ if and only if $z + c\,\pi_t(gv) \in \pi_t(Q)$ for every $v \in \cV(P)$. This condition is trivial if $\pi_t(gv) = 0$. Otherwise, the ray from $z$ in the direction $\pi_t(gv)$ leaves $\pi_t(Q)$ at a boundary point, which is its last point of intersection with a face of $\skel_t(Q)$, because the faces are contained in $\pi_t(Q)$ and cover its boundary. Hence, the largest possible value of $c$ for the point $z$ is the minimum over $v$ in the proposition.

It remains to show that the maximum over $z$ is equal to $c := \cN_{P,Q}(g, t)$. Choose $z \in t^\perp$ with $c\,\pi_t(gP) + z \subseteq \pi_t(Q)$. Then $c > 0$, and since $\pi_t(gP)$ contains a neighborhood of $0$ in $t^\perp$, it follows that $z$ is an interior point of $\pi_t(Q)$ relative to $t^\perp$.
\end{proof}

The faces in this proposition are the shadows of the same ridges of $Q$ in every position, and in general, the parameter $c$ of a point of intersection is a quotient of two determinants in the coordinates of $z$, $t$, $gv$ and the vertices of the ridge. In this way, the calculation of $\cN(P, Q)$ becomes a max-min problem for explicit functions.

\subsection{A linear program for the Nieuwland function} \label{subsec:lp}

Throughout this subsection, let $P$, $Q$ and $(g, t)$ be as in Proposition~\ref{prop:skeleton}. The face that attains the maximum over $F$ in this proposition depends on the position. However, the faces are only needed to determine the point at which a ray leaves $\pi_t(Q)$, and this point can also be determined by either of the following two observations, which do not involve any faces. We say that a point $x \in \RR^n$ lies \emph{above} the point $\pi_t(x)$ of $t^\perp$.
\begin{enumerate}[label=\textup{(\roman*)}, ref=\textup{(\roman*)}]
\item \label{obs:above} A point of $t^\perp$ belongs to $\pi_t(Q)$ if and only if some point of $Q$ lies above it.
\item \label{obs:separate} A point of $t^\perp$ lies outside $\pi_t(Q)$ if and only if some supporting hyperplane of $\pi_t(Q)$ separates it from $\pi_t(Q)$.
\end{enumerate}
The first observation leads to a linear program, and the second one leads to its dual.

The points above $z + c\,\pi_t(gv)$ are the points $c\,gv + z + \zeta t$ with $\zeta \in \RR$. By \ref{obs:above}, the ray from $z$ in the direction $\pi_t(gv)$ leaves $\pi_t(Q)$ at the largest number $c$ such that $c\,gv + z + \zeta t \in Q$ for some $\zeta \in \RR$. The maximum over the faces has been replaced by the search for a point of $Q$ above the ray, and the additional unknown $\zeta$ is the height of this point. All rays are now considered simultaneously, and $z$ is treated as a further unknown. Then $\cN_{P,Q}(g, t)$ is the largest number $c$ for which there exist a vector $z$ and heights $\zeta_v$ such that
\begin{equation} \label{eq:heights}
c\,gv + z + \zeta_v t \in Q \qquad \text{for every } v \in \cV(P) .
\end{equation}
Since $Q$ is described by finitely many linear inequalities, these conditions are linear in the unknowns $c$, $z$ and $\zeta_v$. The following notion allows us to write them down explicitly.

\begin{definition} \label{def:support}
Let $K \subseteq \RR^n$ be a nonempty compact convex set. The \emph{support function} of $K$ is the function $h_K \colon \RR^n \to \RR$ given by
\[
h_K(u) := \max_{x \in K} \, \langle x, u \rangle .
\]
\end{definition}

If $u$ is a unit vector, then $h_K(u)$ is the signed distance between the origin and the supporting hyperplane of $K$ with the outward normal vector $u$. The support function satisfies $h_K(\lambda u) = \lambda h_K(u)$ and $h_K(u + u') \le h_K(u) + h_K(u')$ for all $u, u' \in \RR^n$ and $\lambda \ge 0$. Moreover, compact convex sets $K$ and $K'$ satisfy $K \subseteq K'$ if and only if $h_K(u) \le h_{K'}(u)$ for every $u$.

The polytope $Q$ consists of all points $x$ such that $\langle x, \nu \rangle \le h_Q(\nu)$ for every outward unit normal vector $\nu$ of a facet of $Q$. Therefore, Equation~\eqref{eq:heights} is equivalent to the inequalities
\begin{equation} \label{eq:lp}
c\,\langle gv, \nu \rangle + \langle z, \nu \rangle + \zeta_v \langle t, \nu \rangle \le h_Q(\nu)
\end{equation}
for all $v \in \cV(P)$ and all such vectors $\nu$. The maximization of $c$ under these constraints is a linear program. The position only affects the coefficients, but not the number or the form of the constraints. In particular, the combinatorial types of the shadows do not occur.

Observation \ref{obs:separate} corresponds to the dual program, which yields upper bounds for $c$. We multiply the inequalities in Equation~\eqref{eq:lp} by nonnegative numbers $\lambda_{v,\nu}$ and add them. For $v \in \cV(P)$, let $u_v$ be the sum of the vectors $\lambda_{v,\nu}\nu$ over all $\nu$. The unknown $\zeta_v$ cancels if and only if $u_v$ is orthogonal to $t$, and $z$ cancels if and only if the vectors $u_v$ sum to zero. Hence, the dual program searches for suitable vectors in $t^\perp$ with sum zero, which are normal vectors of supporting hyperplanes of $\pi_t(Q)$ as in \ref{obs:separate}. The following theorem states both programs.

\begin{theorem} \label{thm:lp}
Let $P, Q \subseteq \RR^n$ be polytopes with nonempty interior, and let $(g, t)$ be a position.
\begin{enumerate}
\item \label{thm:lp:a} The value $\cN_{P,Q}(g, t)$ is the largest number $c$ for which there exist a vector $z \in \RR^n$ and real numbers $\zeta_v$ for $v \in \cV(P)$ that satisfy Equation~\eqref{eq:heights}.
\item \label{thm:lp:b} The value $\cN_{P,Q}(g, t)$ is the minimum of
\[
\frac{h_Q(u_1) + \dots + h_Q(u_m)}{h_P(g^\T u_1) + \dots + h_P(g^\T u_m)}
\]
over all nonzero vectors $u_1, \dots, u_m \in t^\perp$ with $m \ge 2$ and $u_1 + \dots + u_m = 0$.
\item \label{thm:lp:c} If $P = -P$ and $Q = -Q$, then the value $\cN_{P,Q}(g, t)$ is attained in \ref{thm:lp:a} with $z = 0$, and it is the minimum of $h_Q(u) / h_P(g^\T u)$ over all nonzero vectors $u \in t^\perp$.
\end{enumerate}
\end{theorem}

The denominator in \ref{thm:lp:b} is positive, because it is larger than $\sum_i \langle x, g^\T u_i \rangle = 0$ for every interior point $x$ of $P$.

\begin{proof}
\ref{thm:lp:a} For $v \in \cV(P)$, there is a number $\zeta_v$ with $c\,gv + z + \zeta_v t \in Q$ if and only if the point $c\,\pi_t(gv) + \pi_t(z)$ belongs to $\pi_t(Q)$. Since $\pi_t(Q)$ is convex, this holds for every $v \in \cV(P)$ if and only if $c\,\pi_t(gP) + \pi_t(z) \subseteq \pi_t(Q)$.

\noindent \ref{thm:lp:b} Let $c_0 := \cN_{P,Q}(g, t)$, and choose $z \in t^\perp$ with $c_0\,\pi_t(gP) + z \subseteq \pi_t(Q)$. Comparing the support functions of these sets, we obtain $c_0\,h_P(g^\T u) + \langle z, u \rangle \le h_Q(u)$ for every $u \in t^\perp$. Adding these inequalities for $u_1, \dots, u_m$ shows that $c_0$ is at most the quotient in \ref{thm:lp:b}. It remains to find vectors for which equality holds. By \ref{thm:lp:a}, the number $c_0$ is the maximum of $c$ under the constraints in Equation~\eqref{eq:lp}. By the duality theorem of linear programming, there are nonnegative numbers $\lambda_{v,\nu}$ such that the sum of the inequalities in Equation~\eqref{eq:lp} multiplied by $\lambda_{v,\nu}$ is the inequality $c \le c_0$. In terms of the vectors $u_v := \sum_\nu \lambda_{v,\nu}\nu$, this means that $u_v \in t^\perp$ for every $v$, that $\sum_v u_v = 0$ and $\sum_v \langle gv, u_v \rangle = 1$, and that $\sum_{v,\nu} \lambda_{v,\nu}h_Q(\nu) = c_0$. The properties of support functions imply that $\sum_v h_Q(u_v) \le c_0$ and $\sum_v h_P(g^\T u_v) \ge \sum_v \langle v, g^\T u_v \rangle = 1$. Therefore, the quotient in \ref{thm:lp:b} is at most $c_0$ for the nonzero vectors among the $u_v$.

\noindent \ref{thm:lp:c} If $c\,\pi_t(gP) + z \subseteq \pi_t(Q)$, then $c\,\pi_t(gP) - z \subseteq \pi_t(Q)$ by central symmetry, and $c\,\pi_t(gP) \subseteq \pi_t(Q)$ by convexity. Hence, $\cN_{P,Q}(g, t)$ is the largest number $c$ such that $c\,h_P(g^\T u) \le h_Q(u)$ for every $u \in t^\perp$. Both claims follow, because $h_P(g^\T u) > 0$ for every $u \ne 0$.
\end{proof}

\section{Cubes and cross-polytopes} \label{sec:cubes}

In this section, we prove Theorem~\ref{thm:A} by reducing the calculation of both Nieuwland constants to a problem about singular values of matrices. For $k \ge 1$, let
\[
\cube_k := [-\tfrac12, \tfrac12]^k
\qquad \text{and} \qquad
\cross_k := \{x \in \RR^k : \lVert x \rVert_1 \le 1\} = \conv\{\pm e_1, \dots, \pm e_k\} .
\]
Thus, $\cube_k$ is the $k$-dimensional unit cube, and $\cross_k$ is a $k$-dimensional cross-polytope. Since Nieuwland constants are invariant under similarities, Theorem~\ref{thm:A} is equivalent to the equations $\cN(\cube_n) = \cN(\cross_n) = f_n$, where $n \ge 2$ is fixed throughout this section.

The main idea is to relate both Nieuwland constants to the singular values of the real $(n-1) \times n$ matrices whose columns have $\ell_1$-norm at most $1$. Such a matrix describes a linear map from $\RR^n$ to $\RR^{n-1}$ that maps $\cross_n$ into $\cross_{n-1}$, because its columns are the images of $e_1, \dots, e_n$. Suppose first that all singular values of the matrix are equal to $c$. Then the image of $\cross_n$ is congruent to a shadow of $c\cross_n$. Since $\cross_{n-1}$ can be identified with the shadow of $\cross_n$ in the direction $e_n$, it follows that the Nieuwland constant of $\cross_n$ is at least $c$. Matrices with different singular values do not correspond to positions in this way, but they are needed for the upper bounds. We show that a position at which the Nieuwland function of $\cube_n$ attains its maximum yields a matrix of the kind above whose singular values are at least $\cN(\cube_n)$. For this reason, we consider the maximum $\rho_n$ of the smallest singular value over all these matrices. We prove that both Nieuwland constants are equal to $\rho_n$, and we determine the matrices at which this maximum is attained, which yields $\rho_n = f_n$.

The proof of Theorem~\ref{thm:A} consists of four components, which are the inequalities in the chain
\[
f_n
\leby{Proposition~\ref{prop:crosslower}} \cN(\cross_n)
\lebyusing{Proposition~\ref{prop:transpose}}{Theorem~\ref{thm:lp}} \cN(\cube_n)
\lebyusing{Proposition~\ref{prop:cubeupper}}{Theorem~\ref{thm:lp}} \rho_n
\leby{Proposition~\ref{prop:optimal}} f_n .
\]
Every inequality is labeled with the proposition that proves it, and Theorem~\ref{thm:lp} is used for the second and the third one. The four inequalities are proved in Sections~\ref{subsec:crosslower}, \ref{subsec:transpose}, \ref{subsec:positions} and~\ref{subsec:optimal}, in this order, and the idea of each proof is explained at the beginning of the corresponding section. The proofs use a description of the number $f_n$ by triangular matrices from Section~\ref{subsec:triangular} and results on balls in the $\ell_1$-norm from Section~\ref{subsec:balls}. The conjecture of Huber--Shultz--Wetzel~\cite{HSW2018} from 2018 is proved in Section~\ref{subsec:conjecture}.

\begin{proof}[Proof of Theorem~\ref{thm:A}]
By Propositions~\ref{prop:crosslower}, \ref{prop:transpose}, \ref{prop:cubeupper} and~\ref{prop:optimal}, the inequalities in the chain above hold. Since the chain begins and ends with $f_n$, all numbers in it are equal.
\end{proof}

The following notation is used in the rest of this section. The entries and the columns of a matrix $X$ are denoted by $x_{ij}$ and $x_j$, and those of a matrix $X'$ by $x'_{ij}$ and $x'_j$. Let $\cX_n$ be the set of all real $(n-1) \times n$ matrices whose columns have $\ell_1$-norm at most $1$, that is, whose columns belong to $\cross_{n-1}$. The smallest singular value of a real $(n-1) \times n$ matrix $X$ is denoted by $\sigmin(X)$, and it is the minimum of $\lVert X^\T u \rVert_2$ over all unit vectors $u \in \RR^{n-1}$. With this notation, $\rho_n = \max\{\sigmin(X) : X \in \cX_n\}$, where the maximum exists because $\cX_n$ is compact.

\subsection{Triangular matrices and the number \texorpdfstring{$f_n$}{f\_n}} \label{subsec:triangular}

In this subsection, we describe the number $f_n$ by triangular matrices, which also explains the recursion in Theorem~\ref{thm:A}. We consider upper triangular $(n-1) \times n$ matrices whose rows are pairwise orthogonal and have the same length $c$, and whose columns have $\ell_1$-norm~$1$. For $n = 3$, an example is the matrix
\[
\begin{pmatrix} 1 & -\frac14 & -\frac14 \\[0.5ex] 0 & \frac34 & -\frac34 \end{pmatrix} ,
\]
whose rows have length $\frac34\sqrt2 = f_3$. The idea is to determine these matrices column by column. The condition on the first column determines an angle, and after the first row and the first column have been removed, the remaining matrix has to satisfy conditions of the same form, in which only the value of one parameter has changed. The repeated change of this parameter is described by the recursion in Theorem~\ref{thm:A}, and the construction succeeds if the parameter is equal to $1$ after $n - 1$ steps. This condition is the equation $T_{n-1}(c) = 1$, which holds for $c = f_n$.

The matrix in this example is normalized in the following sense.

\begin{definition} \label{def:normalized}
A real $k \times (k+1)$ matrix $X$ is called \emph{normalized} if $x_{ii} > 0$ for every $i$ and $x_{ij} < 0$ for $i < j$.
\end{definition}

The change of the parameter is described by the following function. Let $c > 1$ and $0 \le s \le 1$. There is exactly one angle $\alpha$ such that
\begin{equation} \label{eq:angle}
c\cos\alpha + s\sin\alpha = 1
\qquad \text{and} \qquad
0 < \alpha \le \tfrac\pi2 ,
\end{equation}
because the left side of the equation is a strictly concave function of $\alpha$ on $[0, \frac\pi2]$ that is larger than $1$ at $0$ and at most $1$ at $\frac\pi2$. We define $\step_c(s) := s\cos\alpha + c\sin\alpha$, which is larger than $s$ because $c > s$ and $\sin\alpha \ge 1 - \cos\alpha$. Solving Equation~\eqref{eq:angle} for $\cos\alpha$ and $\sin\alpha$ yields
\[
\step_c(s) = \frac{2cs + (c^2 - s^2)\sqrt{c^2 + s^2 - 1}}{c^2 + s^2} .
\]
Hence, the functions in Theorem~\ref{thm:A} satisfy $T_{i+1}(c) = \step_c(T_i(c))$ whenever $0 \le T_i(c) \le 1$, and the sequence $T_0(c), T_1(c), T_2(c), \dots$ is increasing as long as its terms are at most $1$.

The next lemma connects this function with triangular matrices. The number $s$ is the parameter that changes when the first row and the first column are removed. For $k = 0$, which is the start of an induction, the matrix is empty, and its column has $\ell_1$-norm~$0$.

\begin{lemma} \label{lem:triangular}
Let $c > 1$, $s \ge 0$ and $k \ge 0$. The following two conditions are equivalent.
\begin{enumerate}
\item \label{lem:triangular:a} There are numbers $s_0 < s_1 < \dots < s_k$ with $s_0 = s$, $s_k = 1$ and $s_i = \step_c(s_{i-1})$ for $1 \le i \le k$.
\item \label{lem:triangular:b} There are a normalized upper triangular $k \times (k+1)$ matrix $X$ and a unit vector $t = (t_1, \dots, t_{k+1})$ with positive entries such that $XX^\T = c^2 I$, $Xt = 0$ and $\lVert x_j \rVert_1 = 1 - st_j$ for every $j$.
\end{enumerate}
\end{lemma}

\begin{proof}
We use induction on $k$. For $k = 0$, both conditions are equivalent to $s = 1$, since $t = 1$. Let $k \ge 1$. The condition $XX^\T = c^2 I$ means that the rows of $X$ are pairwise orthogonal and have length $c$. Hence, the normalized upper triangular $k \times (k+1)$ matrices with this property are exactly the matrices
\[
X = \begin{pmatrix} c\cos\alpha & -c\sin\alpha\,t'^\T \\ 0 & X' \end{pmatrix} ,
\]
where $0 < \alpha < \frac\pi2$, $X'$ is a normalized upper triangular $(k-1) \times k$ matrix with $X'X'^\T = c^2 I$, and $t' = (t'_1, \dots, t'_k)$ is a unit vector with positive entries and $X't' = 0$. The kernel of such a matrix is spanned by the unit vector $t = (\sin\alpha, \, \cos\alpha\,t')$, whose entries are positive.

For the first column of $X$, the condition on the $\ell_1$-norm in \ref{lem:triangular:b} reads $c\cos\alpha + s\sin\alpha = 1$. Since $c > 1$ and $\cos\alpha + \sin\alpha > 1$, it implies that $s < 1$ and that $\alpha$ is the angle in Equation~\eqref{eq:angle}. For the other columns of $X$, the condition then reads
\[
\lVert x'_j \rVert_1 = 1 - s\cos\alpha\,t'_j - c\sin\alpha\,t'_j = 1 - \step_c(s)\,t'_j \qquad \text{for } 1 \le j \le k .
\]
Consequently, \ref{lem:triangular:b} holds for the numbers $s$ and $k$ if and only if $s < 1$ and \ref{lem:triangular:b} holds for the numbers $\step_c(s)$ and $k - 1$. Since $\step_c(s) > s$, the same is true for \ref{lem:triangular:a}, and the claim follows by induction.
\end{proof}

For $s = 0$ and $k = n - 1$, the condition on the columns in Lemma~\ref{lem:triangular}\ref{lem:triangular:b} is that they have $\ell_1$-norm~$1$, and the numbers $s_i$ in \ref{lem:triangular:a} are the numbers $T_i(c)$. To show that $f_n$ is the only number $c$ for which \ref{lem:triangular:a} holds in this case, we compare these numbers for different values of $c$.

\begin{lemma} \label{lem:step}
Let $1 < c \le c'$ and $0 \le s \le s' \le 1$ with $(c, s) \ne (c', s')$. If $\step_{c'}(s') \le 1$, then $\step_c(s) < \step_{c'}(s')$.
\end{lemma}

\begin{proof}
Let $\alpha$ and $\alpha'$ be the angles in Equation~\eqref{eq:angle} for the pairs $(c, s)$ and $(c', s')$. By concavity, the function $c'\cos\beta + s'\sin\beta$ of $\beta \in [0, \frac\pi2]$ is smaller than $1$ for $\beta > \alpha'$. Since it is at least $1$ for $\beta = \alpha$, it follows that $\alpha \le \alpha'$. Equation~\eqref{eq:angle} and the definition of $\step_c(s)$ yield $1 \pm \step_c(s) = (c \pm s)(\cos\alpha \pm \sin\alpha)$, and the analogous equations hold for $c'$, $s'$ and $\alpha'$. The equation with the minus signs shows that $\alpha' \le \frac\pi4$, because $\step_{c'}(s') \le 1$. Since $\cos + \sin$ is increasing on $[0, \frac\pi4]$, the claim follows from the equation with the plus signs.
\end{proof}

The next lemma shows in particular that the number $f_n$ in Theorem~\ref{thm:A} is well-defined.

\begin{lemma} \label{lem:fn}
There is a smallest real number $c > 1$ with $T_{n-1}(c) = 1$, which is the number $f_n$ in Theorem~\ref{thm:A}. Moreover, $f_n$ is the only real number $c > 1$ such that $T_0(c) < T_1(c) < \dots < T_{n-1}(c) = 1$.
\end{lemma}

\begin{proof}
The functions $T_i$ are continuous and satisfy $T_i(1) = 0$. We show by induction on $m \ge 2$ that there is a smallest real number $f_m > 1$ with $T_{m-1}(f_m) = 1$, and that $f_{m+1} < f_m$. For $m = 2$, the number $f_2 = \sqrt2$ exists because $T_1(c) = \sqrt{c^2 - 1}$. If $f_m$ exists, then $T_m(f_m) = \step_{f_m}(1) = f_m > 1$, because the angle in Equation~\eqref{eq:angle} is $\frac\pi2$ for $s = 1$. By continuity, there is a smallest number $f_{m+1} > 1$ with $T_m(f_{m+1}) = 1$, and it is smaller than $f_m$, which completes the induction.

For $1 \le i \le n - 2$, the inequality $f_n < f_{i+1}$ implies that $T_i(f_n) < 1$. Therefore, the sequence $T_0(f_n), \dots, T_{n-1}(f_n)$ is increasing. Suppose that another number $c > 1$ also satisfies $T_0(c) < T_1(c) < \dots < T_{n-1}(c) = 1$. Then $c > f_n$ by the definition of $f_n$. Since $T_0 = 0$ and $T_i(c) \le 1$ for every $i \le n - 1$, Lemma~\ref{lem:step} yields $T_i(f_n) < T_i(c)$ for $1 \le i \le n - 1$ by induction. This contradicts $T_{n-1}(f_n) = 1 = T_{n-1}(c)$.
\end{proof}

These lemmas yield the following description of the number $f_n$ by triangular matrices.

\begin{proposition} \label{prop:triangular}
Let $c > 1$. There is a normalized upper triangular matrix $X \in \cX_n$ with $XX^\T = c^2 I$ whose columns have $\ell_1$-norm~$1$ if and only if $c = f_n$.
\end{proposition}

\begin{proof}
Let $X$ be a normalized upper triangular $(n-1) \times n$ matrix with $XX^\T = c^2 I$. Its kernel is spanned by a unit vector with positive entries, as shown in the proof of Lemma~\ref{lem:triangular}. By this lemma, a matrix $X$ of this form whose columns have $\ell_1$-norm~$1$ exists if and only if $T_0(c) < T_1(c) < \dots < T_{n-1}(c) = 1$, which is equivalent to $c = f_n$ by Lemma~\ref{lem:fn}.
\end{proof}

\subsection{The lower bound for the cross-polytope} \label{subsec:crosslower}

In this subsection, we prove the inequality $f_n \le \cN(\cross_n)$. As explained at the beginning of this section, the idea is that a matrix in $\cX_n$ whose singular values are all equal to $c$ maps $\cross_n$ onto a shadow of a copy of $c\cross_n$. By Proposition~\ref{prop:triangular}, there is such a matrix for $c = f_n$.

\begin{proposition} \label{prop:crosslower}
If $X \in \cX_n$ is a matrix with $XX^\T = c^2 I$ for some $c > 0$, then the Nieuwland constant of $\cross_n$ is at least $c$. In particular, the Nieuwland constant of $\cross_n$ is at least $f_n$.
\end{proposition}

\begin{proof}
The rows of $\frac1c X$ are orthonormal, so there is a rotation $g \in SO(n)$ whose first $n - 1$ rows are the rows of $\frac1c X$. We identify $e_n^\perp$ with $\RR^{n-1}$. Then the columns of $X$ are the points $c\,\pi_{e_n}(ge_j)$ with $1 \le j \le n$, and they belong to $\cross_{n-1} = \pi_{e_n}(\cross_n)$. Since $\cross_n$ has the vertices $\pm e_1, \dots, \pm e_n$, it follows that $c\,\pi_{e_n}(g\cross_n) \subseteq \pi_{e_n}(\cross_n)$, and hence $\cN(\cross_n) \ge c$. The second claim follows from the first one by Proposition~\ref{prop:triangular}.
\end{proof}

\subsection{From the cross-polytope to the cube} \label{subsec:transpose}

In this subsection, we prove the inequality $\cN(\cross_n) \le \cN(\cube_n)$. The idea is to transpose a matrix that is provided by Theorem~\ref{thm:lp}. A position at which the Nieuwland function of $\cross_n$ attains its maximum yields an $n \times n$ matrix whose columns have $\ell_1$-norm at most $1$, and which differs from a multiple of a rotation only by a matrix of rank at most $1$. The transpose of this matrix has the same form, and since its rows have $\ell_1$-norm at most $1$, it maps the cube $\cube_n$ into itself.

\begin{proposition} \label{prop:transpose}
The Nieuwland constant of $\cross_n$ is at most the Nieuwland constant of $\cube_n$.
\end{proposition}

\begin{proof}
Let $c := \cN(\cross_n)$, and let $(g, t)$ be a position at which the Nieuwland function of $\cross_n$ takes the value $c$. By Theorem~\ref{thm:lp}\ref{thm:lp:a} and~\ref{thm:lp:c}, there are heights $\zeta_1, \dots, \zeta_n$ such that $c\,ge_j + \zeta_j t \in \cross_n$ for every $j$. These points are the columns of the matrix $Y := c\,g + t\zeta^\T$, where $\zeta$ is the column vector with entries $\zeta_1, \dots, \zeta_n$. Hence, the rows of $Y^\T = c\,g^\T + \zeta t^\T$ have $\ell_1$-norm at most $1$, which implies that $Y^\T \cube_n \subseteq \cube_n$. Choose a unit vector $t'$ such that $\zeta$ is a multiple of $t'$. Then $\pi_{t'}(Y^\T x) = c\,\pi_{t'}(g^\T x)$ for every $x \in \RR^n$, and therefore $c\,\pi_{t'}(g^\T \cube_n) = \pi_{t'}(Y^\T \cube_n) \subseteq \pi_{t'}(\cube_n)$. Consequently, the Nieuwland function of $\cube_n$ is at least $c$ at the position $(g^\T, t')$.
\end{proof}

\subsection{Balls in the \texorpdfstring{$\ell_1$}{l\_1}-norm} \label{subsec:balls}

In this subsection, we study finitely many closed balls in the $\ell_1$-norm that intersect pairwise. Such balls need not have a common point. For example, the four balls of radius $2$ with the centers $(1, 1, 1)$, $(1, -1, -1)$, $(-1, 1, -1)$ and $(-1, -1, 1)$ in $\RR^3$ intersect pairwise, but they have no common point. We show that a common point exists if the Euclidean distances between the centers are sufficiently large compared with the radii. The idea is that the difference of two centers then has exactly one large coordinate, and that one center differs from all others in the same large coordinate. This also yields an ordering of the centers, which is needed in Section~\ref{subsec:optimal}.

Let $k \ge 1$, let $J$ be a finite set with at least two elements, and let $y_j \in \RR^k$ and $r_j > 0$ for $j \in J$ be points and numbers such that
\begin{equation} \label{eq:balls}
\lVert y_j - y_l \rVert_1 \le r_j + r_l
\quad \text{and} \quad
\lVert y_j - y_l \rVert_2^2 > r_j^2 + r_l^2
\qquad \text{for all } j \ne l \text{ in } J .
\end{equation}
The first inequality means that the closed balls with centers $y_j$ and radii $r_j$ in the $\ell_1$-norm intersect pairwise. The second one is the condition on the Euclidean distances, and the example above shows that it cannot be weakened to $\ge$. The $i$-th coordinate of $y_j$ is denoted by $y_{ij}$. These points and numbers are fixed throughout this subsection.

The first lemma concerns the difference of two centers.

\begin{lemma} \label{lem:dominant}
Let $j, l \in J$ with $j \ne l$. Then there is exactly one coordinate $i$ such that $\lvert y_{ij} - y_{il} \rvert > \max(r_j, r_l)$.
\end{lemma}

\begin{proof}
Let $r := \max(r_j, r_l)$ and $r' := \min(r_j, r_l)$. On the polytope of all vectors $x \in \RR^k$ with $\lVert x \rVert_1 \le r + r'$ and $\lvert x_i \rvert \le r$ for every $i$, the convex function $\lVert x \rVert_2^2$ attains its maximum at a vertex, and hence this maximum is at most $r^2 + r'^2$. By Equation~\eqref{eq:balls}, the vector $y_j - y_l$ satisfies the first condition, but it does not belong to this polytope. Therefore, it has a coordinate of absolute value larger than $r$. If there were two such coordinates, then $\lVert y_j - y_l \rVert_1$ would be larger than $2r \ge r_j + r_l$, contradicting Equation~\eqref{eq:balls}.
\end{proof}

\begin{definition} \label{def:dominant}
The coordinate $i$ in Lemma~\ref{lem:dominant} is called the \emph{dominant coordinate} of the pair $\{j, l\}$ and is denoted by $\coord(j, l)$. For this coordinate, let $\gap(j, l) := \lvert y_{ij} - y_{il} \rvert$, so that
\begin{equation} \label{eq:gap}
\gap(j, l) > \max(r_j, r_l) \ge \tfrac12(r_j + r_l) .
\end{equation}
\end{definition}

The next lemma restricts the dominant coordinates of pairs with common elements.

\begin{lemma} \label{lem:pairs}
Let $j, l, m \in J$ be distinct.
\begin{enumerate}
\item \label{lem:pairs:a} If $\coord(j, l) = \coord(j, m) = i$, then $y_{ij}$ is either larger than both $y_{il}$ and $y_{im}$ or smaller than both of them. Moreover, $\coord(l, m)$ is different from $i$.
\item \label{lem:pairs:b} The coordinates $\coord(j, l)$, $\coord(l, m)$ and $\coord(j, m)$ are not pairwise distinct.
\item \label{lem:pairs:c} If $m' \in J$ is different from $j$, $l$ and $m$, then the coordinates $\coord(j, l)$, $\coord(l, m)$ and $\coord(m, m')$ are not all equal.
\end{enumerate}
\end{lemma}

\begin{proof}
\ref{lem:pairs:a} If $y_{ij}$ were between $y_{il}$ and $y_{im}$, then $\lVert y_l - y_m \rVert_1$ would be at least $\gap(j, l) + \gap(j, m)$, which is larger than $r_l + r_m$ by Equation~\eqref{eq:gap}. This contradicts Equation~\eqref{eq:balls}. If $\coord(l, m)$ were also equal to $i$, then this argument would apply to each of the three elements, but one of the numbers $y_{ij}$, $y_{il}$ and $y_{im}$ lies between the other two.

\noindent \ref{lem:pairs:b} Suppose that the three coordinates are pairwise distinct. By the triangle inequality, the absolute values of the three differences between $y_j$, $y_l$ and $y_m$ in the coordinate $\coord(j, l)$ have sum at least $2\gap(j, l)$, and the analogous statement holds for the other two coordinates. Hence, the $\ell_1$-norms of the three differences have sum at least $2(\gap(j, l) + \gap(l, m) + \gap(j, m))$, which is larger than $2(r_j + r_l + r_m)$ by Equation~\eqref{eq:gap}. This contradicts Equation~\eqref{eq:balls}.

\noindent \ref{lem:pairs:c} Suppose that all three coordinates are equal to $i$. By \ref{lem:pairs:a}, we may assume after a sign change of this coordinate that $y_{il}$ is larger than $y_{ij}$ and $y_{im}$, and that $y_{im'}$ is larger than $y_{im}$. By Equation~\eqref{eq:balls}, both of the sums
\[
\lVert y_j - y_l \rVert_1 + \lVert y_m - y_{m'} \rVert_1
\qquad \text{and} \qquad
\lVert y_l - y_m \rVert_1 + \lVert y_j - y_{m'} \rVert_1
\]
are at most $r_j + r_l + r_m + r_{m'}$, which is smaller than the sum of the four gaps $\gap(j, l)$, $\gap(m, m')$, $\gap(l, m')$ and $\gap(j, m)$ by Equation~\eqref{eq:gap}. We obtain a contradiction by showing that one of the two sums is at least as large as this sum. The contribution of the coordinate $i$ to each of the two sums is at least $y_{il} + y_{im'} - y_{ij} - y_{im}$, which is equal to $\gap(j, l) + \gap(m, m')$. By \ref{lem:pairs:a}, the coordinates $\coord(l, m')$ and $\coord(j, m)$ are different from $i$. If they are distinct, then the triangle inequality shows that they contribute at least $2\gap(l, m')$ and $2\gap(j, m)$ to the two sums together, which implies the claim. If both are equal to the same coordinate, then this coordinate contributes at least $\gap(l, m') + \gap(j, m)$ to one of the two sums, because all real numbers $a_1, \dots, a_4$ satisfy
\[
\lvert a_1 - a_2 \rvert + \lvert a_3 - a_4 \rvert \le \max\bigl(\lvert a_1 - a_3 \rvert + \lvert a_2 - a_4 \rvert, \, \lvert a_1 - a_4 \rvert + \lvert a_2 - a_3 \rvert\bigr) . \qedhere
\]
\end{proof}

As a consequence, one point is extreme in the same coordinate with respect to all others.

\begin{lemma} \label{lem:center}
There exist an element $m \in J$ and a coordinate $i$ such that $\coord(m, j) = i$ for every $j \in J$ with $j \ne m$. Moreover, $y_{im}$ is either larger than all numbers $y_{ij}$ with $j \ne m$ or smaller than all of them.
\end{lemma}

\begin{proof}
The second claim follows from the first one by Lemma~\ref{lem:pairs}\ref{lem:pairs:a}. For $m \in J$ and a coordinate $i$, let $J_{m,i}$ be the set of all $j \in J \setminus \{m\}$ with $\coord(m, j) = i$. We choose $m$ and $i$ such that $J_{m,i}$ has as many elements as possible, and we show that $J_{m,i} = J \setminus \{m\}$. This is trivial if $J$ has two elements. Otherwise, $J_{m,i}$ has at least two elements, because two of the pairs in every three-element subset of $J$ have the same dominant coordinate by Lemma~\ref{lem:pairs}\ref{lem:pairs:b}. Suppose that an element $l \in J \setminus \{m\}$ does not belong to $J_{m,i}$, and let $i' := \coord(m, l)$. For $j \in J_{m,i}$, the coordinate $\coord(j, l)$ is equal to $i$ or to $i'$ by Lemma~\ref{lem:pairs}\ref{lem:pairs:b}. If it were equal to $i$, then for another element $j'$ of $J_{m,i}$, the coordinates $\coord(j', m)$, $\coord(m, j)$ and $\coord(j, l)$ would all be equal to $i$, contradicting Lemma~\ref{lem:pairs}\ref{lem:pairs:c}. Therefore, $\coord(l, j) = i'$ for every $j \in J_{m,i}$ and for $j = m$. This means that $J_{l,i'}$ has more elements than $J_{m,i}$, which is a contradiction.
\end{proof}

A common point of all balls can now be found on the boundary of the ball with center $y_m$.

\begin{lemma} \label{lem:commonpoint}
There is a point $z \in \RR^k$ with $\lVert y_j - z \rVert_1 \le r_j$ for every $j \in J$.
\end{lemma}

\begin{proof}
Let $m$ and $i$ be as in Lemma~\ref{lem:center}. After a sign change of the $i$-th coordinate, we may assume that $y_{im}$ is larger than all numbers $y_{ij}$ with $j \ne m$. Let $z := y_m - r_m e_i$, so that $\lVert y_m - z \rVert_1 = r_m$. For $j \ne m$, the vectors $y_j - z$ and $y_j - y_m$ differ only in the $i$-th coordinate, whose absolute value is $\gap(m, j) - r_m$ for $y_j - z$ and $\gap(m, j)$ for $y_j - y_m$. Hence, Equation~\eqref{eq:balls} gives $\lVert y_j - z \rVert_1 = \lVert y_j - y_m \rVert_1 - r_m \le r_j$.
\end{proof}

By applying Lemma~\ref{lem:center} repeatedly, we obtain the following ordering of the points.

\begin{lemma} \label{lem:order}
Suppose that $J = \{1, \dots, n\}$. After a permutation of $J$, there are distinct coordinates $i_1, \dots, i_{n-1}$ such that $\coord(j, l) = i_j$ for $1 \le j < l \le n$. Moreover, the $i_j$-th coordinate of $y_j$ is either larger than that of every $y_l$ with $l > j$ or smaller than all of them.
\end{lemma}

\begin{proof}
We apply Lemma~\ref{lem:center} to $J$, remove the element $m$ from $J$, apply the lemma to the remaining set, and continue until only one element remains. If the elements are numbered in the order of their removal, then the claims on $\coord(j, l)$ and on the coordinates of the points hold. The coordinates $i_1, \dots, i_{n-1}$ are distinct, because $i_j = i_{j'}$ for some $j < j' < n$ would imply that $\coord(j, j')$, $\coord(j, n)$ and $\coord(j', n)$ are equal, which contradicts Lemma~\ref{lem:pairs}\ref{lem:pairs:a}.
\end{proof}

\subsection{From the cube to matrices} \label{subsec:positions}

In this subsection, we prove the inequality $\cN(\cube_n) \le \rho_n$ by constructing a matrix in $\cX_n$ whose singular values are at least $\cN(\cube_n)$. Let $c := \cN(\cube_n)$, which is larger than $1$ because $c \ge f_n$ by Propositions~\ref{prop:crosslower} and~\ref{prop:transpose}, and let $(g, t)$ be a position at which the Nieuwland function of $\cube_n$ takes the value $c$. These objects are fixed throughout this subsection. The support function of $\cube_n$ takes the value $\frac12\lVert u \rVert_1$ at $u$, and hence Theorem~\ref{thm:lp}\ref{thm:lp:c} yields
\begin{equation} \label{eq:section}
c\,\lVert g^\T u \rVert_1 \le \lVert u \rVert_1 \qquad \text{for every } u \in t^\perp .
\end{equation}
In other words, the linear map described by the matrix $c\,g^\T$ maps the section $\cross_n \cap t^\perp$ of $\cross_n$ into $\cross_n$. The idea is to extend the restriction of this map to $t^\perp$ to a linear map on $\RR^n$ that maps the whole cross-polytope $\cross_n$ into itself. The extension is determined by one additional vector in $\RR^n$, and the conditions on the images of the vertices of $\cross_n$ mean that this vector is a common point of $n$ balls in the $\ell_1$-norm, which exists by the results in Section~\ref{subsec:balls}. Finally, one row of the matrix that describes the extension is removed, and the other rows are modified such that the resulting matrix belongs to $\cX_n$.

\begin{lemma} \label{lem:extension}
There is a real $n \times n$ matrix $Y$ whose columns have $\ell_1$-norm at most $1$ such that $Yu = c\,g^\T u$ for every $u \in t^\perp$.
\end{lemma}

\begin{proof}
Let $t = (t_1, \dots, t_n)$. If $t_j$ were zero for some $j$, then Equation~\eqref{eq:section} for $u = e_j$ would give $c\,\lVert g^\T e_j \rVert_1 \le 1$, which is impossible because $c > 1$ and $\lVert g^\T e_j \rVert_1 \ge \lVert g^\T e_j \rVert_2 = 1$. Hence, the points $y_j := \frac{c}{t_j} g^\T e_j$ and the numbers $r_j := \frac{1}{\lvert t_j \rvert}$ are well-defined for $j \in J := \{1, \dots, n\}$. For $j \ne l$, the vector $u := \frac{1}{t_j} e_j - \frac{1}{t_l} e_l$ belongs to $t^\perp$, and it satisfies $c\,g^\T u = y_j - y_l$, $\lVert u \rVert_1 = r_j + r_l$ and $\lVert u \rVert_2^2 = r_j^2 + r_l^2$. Therefore, Equation~\eqref{eq:section} yields the first inequality in Equation~\eqref{eq:balls}, and the second one holds because $\lVert y_j - y_l \rVert_2 = c\,\lVert u \rVert_2$. By Lemma~\ref{lem:commonpoint}, there is a point $z \in \RR^n$ with $\lVert y_j - z \rVert_1 \le r_j$ for every $j$. Let $Y := c\,g^\T - zt^\T$. Then $Yu = c\,g^\T u$ for every $u \in t^\perp$, and the $j$-th column of $Y$ is $c\,g^\T e_j - t_j z = t_j(y_j - z)$, whose $\ell_1$-norm is at most $\lvert t_j \rvert r_j = 1$.
\end{proof}

It remains to remove one of the $n$ rows of $Y$ and to modify the other rows accordingly.

\begin{proposition} \label{prop:cubeupper}
The Nieuwland constant of $\cube_n$ is at most $\rho_n$.
\end{proposition}

\begin{proof}
Let $Y$ be the matrix in Lemma~\ref{lem:extension}. The absolute values of all entries of $Y$ have sum at most $n$, so some row of $Y$ has $\ell_1$-norm at most $1$. Let $p = (p_1, \dots, p_n)^\T$ be the transpose of this row, and let $Y_0$ be the $(n-1) \times n$ matrix obtained from $Y$ by removing this row. The $j$-th column of $Y_0$ has $\ell_1$-norm at most $1 - \lvert p_j \rvert$. Since $\lVert p \rVert_2^2 \le \lVert p \rVert_1 \le 1 < c^2$, the matrix $A := I - \frac{1}{c^2} pp^\T$ is positive definite, and its inverse is $A^{-1} = I + \frac{1}{c^2 - \lVert p \rVert_2^2} pp^\T$. Let
\[
X := Y_0 A^{-1} = Y_0 + \frac{1}{c^2 - \lVert p \rVert_2^2} Y_0 p p^\T .
\]
The vector $Y_0 p$ has $\ell_1$-norm at most $\sum_j \lvert p_j \rvert (1 - \lvert p_j \rvert) = \lVert p \rVert_1 - \lVert p \rVert_2^2 < c^2 - \lVert p \rVert_2^2$. Therefore, the $j$-th column of $X$ has $\ell_1$-norm at most $(1 - \lvert p_j \rvert) + \lvert p_j \rvert = 1$, and hence $X \in \cX_n$.

Since $g^\T$ is orthogonal, $\lVert Yu \rVert_2 = c\,\lVert u \rVert_2$ for every $u \in t^\perp$. For $x := Au$, it follows that
\begin{align*}
\lVert Xx \rVert_2^2 = \lVert Y_0 u \rVert_2^2 = \lVert Yu \rVert_2^2 - \langle p, u \rangle^2 &= c^2\lVert u \rVert_2^2 - \langle p, u \rangle^2 \\
&= c^2 \langle Au, u \rangle = c^2 \langle x, A^{-1}x \rangle \ge c^2 \lVert x \rVert_2^2 .
\end{align*}
The vectors $x$ of this form constitute an $(n-1)$-dimensional subspace of $\RR^n$. By the min-max principle, all $n - 1$ singular values of $X$ are at least $c$, and hence $\rho_n \ge c$.
\end{proof}

\subsection{Optimal matrices} \label{subsec:optimal}

In this subsection, we prove the inequality $\rho_n \le f_n$. The idea is to determine the structure of the matrices at which the maximum $\rho_n$ is attained.

\begin{definition} \label{def:optimal}
A matrix $X \in \cX_n$ is called \emph{optimal} if $\sigmin(X) = \rho_n$.
\end{definition}

We show that, up to permutations and sign changes of its rows and columns, every optimal matrix has the properties of the matrix in Proposition~\ref{prop:triangular}, which then implies that $\rho_n = f_n$. We first determine the signs of some of the entries by means of the ordering in Lemma~\ref{lem:order}, which yields a normalized matrix in the sense of Definition~\ref{def:normalized}. The first-order condition for the maximization of the smallest singular value then shows that all singular values of an optimal matrix are equal, and a perturbation argument finally shows that the matrix is triangular.

Since $\rho_n \ge f_n > 1$ by Proposition~\ref{prop:triangular}, the following lemma applies to every optimal matrix.

\begin{lemma} \label{lem:normalform}
Every matrix $X \in \cX_n$ with $\sigmin(X) > 1$ can be transformed into a normalized matrix by permutations and sign changes of its rows and columns.
\end{lemma}

\begin{proof}
Let $c := \sigmin(X)$, and let $t = (t_1, \dots, t_n)$ be a unit vector that spans the kernel of $X$. Then $\lVert Xu \rVert_2 \ge c\,\lVert u \rVert_2$ for every $u \in t^\perp$. If $t_j$ were zero for some $j$, then $\lVert x_j \rVert_2 = \lVert Xe_j \rVert_2 \ge c > 1$, contradicting $\lVert x_j \rVert_2 \le \lVert x_j \rVert_1 \le 1$. After sign changes of the columns, we may therefore assume that $t_j > 0$ for every $j$. The points $y_j := \frac{1}{t_j} x_j \in \RR^{n-1}$ and the numbers $r_j := \frac{1}{t_j}$ satisfy Equation~\eqref{eq:balls} with $J := \{1, \dots, n\}$, because $\lVert y_j \rVert_1 \le r_j$ for every $j$, and because $y_j - y_l$ is the image of the vector $r_j e_j - r_l e_l \in t^\perp$ under $X$, so that $\lVert y_j - y_l \rVert_2^2 \ge c^2(r_j^2 + r_l^2)$.

By Lemma~\ref{lem:order}, we may assume after permutations of the rows and columns and sign changes of the rows that $\coord(j, l) = j$ and $y_{jj} > y_{jl}$ for $1 \le j < l \le n$. Since $\lvert y_{jj} \rvert \le r_j$ and $\lvert y_{jl} \rvert \le r_l$, Equation~\eqref{eq:gap} yields $y_{jj} > y_{jl} + r_l \ge 0$ and $y_{jl} < y_{jj} - r_j \le 0$. The entries of $X$ in row $j$ are the numbers $t_l y_{jl}$, and hence $X$ is normalized.
\end{proof}

The next lemma states the first-order condition for the maximization of the smallest singular value on $\cX_n$. The matrix $\Lambda$ and the numbers $\lambda_j$ are the multipliers of this optimization problem.

\begin{lemma} \label{lem:firstorder}
Let $X$ be an optimal matrix. Then there are a positive semidefinite matrix $\Lambda$ with trace $1$ and numbers $\lambda_1, \dots, \lambda_n \ge 0$ with the following properties.
\begin{enumerate}
\item \label{lem:firstorder:a} The matrix $\Lambda$ satisfies $\Lambda XX^\T = \rho_n^2 \Lambda$.
\item \label{lem:firstorder:b} For every $j$, the $j$-th column of $\Lambda X$ satisfies $\langle \Lambda x_j, x_j \rangle = \lambda_j$, and its entries satisfy $(\Lambda X)_{ij} = \lambda_j \sgn(x_{ij})$ if $x_{ij} \ne 0$.
\item \label{lem:firstorder:c} If $\lambda_j > 0$, then $\lVert x_j \rVert_1 = 1$.
\end{enumerate}
\end{lemma}

\begin{proof}
We obtain $\Lambda$ by separating two convex sets of symmetric matrices of order $n - 1$. The first set consists of the matrices
\[
\tfrac12(X'X^\T + XX'^\T) = \tfrac14(X' + X)(X' + X)^\T - \tfrac14(X' - X)(X' - X)^\T
\]
with $X' \in \cX_n$. Since the matrix $\frac12(X' + X)$ belongs to $\cX_n$, their smallest eigenvalues are at most $\sigmin(\frac12(X' + X))^2 \le \rho_n^2$. The second set consists of all matrices whose smallest eigenvalue is larger than $\rho_n^2$. These sets are disjoint, and $XX^\T$ belongs to the first set and to the closure of the second one. By the separation theorem, there is a symmetric matrix $\Lambda \ne 0$ such that
\[
\tr(\Lambda X'X^\T) \le \tr(\Lambda XX^\T) \le \tr(\Lambda B)
\]
for every $X' \in \cX_n$ and every symmetric matrix $B$ whose smallest eigenvalue is at least $\rho_n^2$.

The second inequality for $B = XX^\T + uu^\T$ with $u \in \RR^{n-1}$ shows that $\Lambda$ is positive semidefinite, and we may assume that its trace is $1$. For $B = \rho_n^2 I$, it yields $\tr(\Lambda(XX^\T - \rho_n^2 I)) \le 0$. Since both factors are positive semidefinite, their product is zero, which proves~\ref{lem:firstorder:a}.

For every $j$, the first inequality for the matrices $X' \in \cX_n$ that differ from $X$ only in the $j$-th column shows that the linear function $\langle \Lambda x_j, \cdot \rangle$ attains its maximum on $\cross_{n-1}$ at $x_j$. This maximum is $\lambda_j := \max_i \lvert (\Lambda X)_{ij} \rvert$, because $\Lambda x_j$ is the $j$-th column of $\Lambda X$. Therefore, $\langle \Lambda x_j, x_j \rangle = \lambda_j$, and equality holds in $\sum_i (\Lambda X)_{ij} x_{ij} \le \lambda_j \sum_i \lvert x_{ij} \rvert \le \lambda_j$, which implies the remaining claims in \ref{lem:firstorder:b} and~\ref{lem:firstorder:c}.
\end{proof}

For normalized matrices, the signs of the entries yield further properties of the multipliers.

\begin{lemma} \label{lem:multipliers}
Let $X$ be a normalized optimal matrix, and let $\Lambda$ and $\lambda_1, \dots, \lambda_n$ be as in Lemma~\ref{lem:firstorder}. Then the numbers $\lambda_1, \dots, \lambda_n$ are positive, and the matrix $\Lambda$ is invertible.
\end{lemma}

\begin{proof}
By Lemma~\ref{lem:firstorder}, the diagonal entries $\Lambda_{ii}$ of $\Lambda$ satisfy
\begin{equation} \label{eq:diagonal}
\rho_n^2 \Lambda_{ii} = \sum_j (\Lambda X)_{ij} x_{ij} = \sum_j \lambda_j \lvert x_{ij} \rvert .
\end{equation}
If $x_{ij} \ne 0$, then the Cauchy--Schwarz inequality for the positive semidefinite matrix $\Lambda$ gives $\lambda_j^2 = (\Lambda X)_{ij}^2 \le \Lambda_{ii} \langle \Lambda x_j, x_j \rangle = \Lambda_{ii} \lambda_j$, and hence $\lambda_j \le \Lambda_{ii}$. Let $a$ be the number of indices $i$ with $\Lambda_{ii} > 0$, and let $b$ be the number of indices $j$ with $\lambda_j > 0$. Dividing Equation~\eqref{eq:diagonal} by $\Lambda_{ii}$, we see that the sum of the numbers $\lvert x_{ij} \rvert$ over all $j$ with $\lambda_j > 0$ is at least $\rho_n^2$ for every $i$ with $\Lambda_{ii} > 0$. We add these inequalities over all such indices $i$. Since the columns of $X$ have $\ell_1$-norm at most $1$, it follows that $\rho_n^2 a \le b$. Moreover, $a$ is positive because $\Lambda$ has trace $1$, and hence $a < b$. Let $j$ be the largest index with $\lambda_j > 0$. For every $i \le n - 1$ with $i \le j$, the entry $x_{ij}$ is nonzero, and hence $\Lambda_{ii} \ge \lambda_j > 0$. If $j \le n - 1$, then $a \ge j \ge b$, which is a contradiction. Therefore, $j = n$ and $a = n - 1$, and hence $b = n$.

To show that $\Lambda$ is invertible, suppose that $\Lambda u = 0$ for some nonzero vector $u = (u_1, \dots, u_{n-1})$, and let $j$ be the largest index with $u_j \ne 0$. Then $\sum_i u_i (\Lambda X)_{il} = \langle \Lambda u, x_l \rangle = 0$ for every $l$. By Lemma~\ref{lem:firstorder}\ref{lem:firstorder:b} and the signs of the entries of $X$, this gives $u_1 + \dots + u_j = 0$ for $l = j + 1$ and $u_j - (u_1 + \dots + u_{j-1}) = 0$ for $l = j$. This implies that $2u_j = 0$, which is a contradiction.
\end{proof}

These results show that all singular values of an optimal matrix are equal.

\begin{lemma} \label{lem:tight}
Every optimal matrix $X$ satisfies $XX^\T = \rho_n^2 I$, and its columns have $\ell_1$-norm~$1$.
\end{lemma}

\begin{proof}
Permutations and sign changes of the rows and columns preserve both properties and the optimality of a matrix. By Lemma~\ref{lem:normalform}, we may therefore assume that $X$ is normalized. Let $\Lambda$ and $\lambda_1, \dots, \lambda_n$ be as in Lemma~\ref{lem:firstorder}. By Lemma~\ref{lem:multipliers}, the matrix $\Lambda$ is invertible and the numbers $\lambda_j$ are positive. Hence, the claims follow from Lemma~\ref{lem:firstorder}\ref{lem:firstorder:a} and~\ref{lem:firstorder:c}.
\end{proof}

It remains to show that the entries of a normalized optimal matrix below the diagonal are zero. Otherwise, the matrix could be perturbed within $\cX_n$ such that one of its singular values increases while the others do not decrease, which contradicts Lemma~\ref{lem:tight}.

\begin{proposition} \label{prop:optimal}
Every normalized optimal matrix is upper triangular, and $\rho_n = f_n$.
\end{proposition}

\begin{proof}
Let $X$ be a normalized optimal matrix, which exists by Lemma~\ref{lem:normalform}. Suppose that $x_{ij} \ne 0$ for some $i > j$. Since all entries $x_{ij}$ with $i \le j$ are nonzero as well, $X$ has at least $\frac12 n(n - 1) + n$ nonzero entries. Let $\cE$ be the space of all real $(n-1) \times n$ matrices $E = (\varepsilon_{ij})$ such that $\varepsilon_{ij} = 0$ whenever $x_{ij} = 0$ and $\sum_i \sgn(x_{ij})\varepsilon_{ij} = 0$ for every $j$. The dimension of $\cE$ is at least $\frac12 n(n - 1)$, which is the dimension of the space of all symmetric matrices of order $n - 1$. Hence, the linear map $E \mapsto XE^\T + EX^\T$ from $\cE$ to this space is surjective or not injective. In both cases, there is a matrix $E \ne 0$ in $\cE$ such that $XE^\T + EX^\T$ is equal to $I$ or to $0$.

For sufficiently small $\eta > 0$, the columns of $X + \eta E$ have the same $\ell_1$-norms as the columns of $X$, and hence $X + \eta E \in \cX_n$. Lemma~\ref{lem:tight} yields
\[
(X + \eta E)(X + \eta E)^\T = \rho_n^2 I + \eta(XE^\T + EX^\T) + \eta^2 EE^\T .
\]
Since the last two summands are positive semidefinite, the smallest singular value of $X + \eta E$ is at least $\rho_n$, and $X + \eta E$ is also optimal. By Lemma~\ref{lem:tight} for $X + \eta E$, the sum of these two summands is zero, and hence $EE^\T = 0$, which contradicts $E \ne 0$. This proves that $X$ is upper triangular. By Lemma~\ref{lem:tight} and Proposition~\ref{prop:triangular}, it follows that $\rho_n = f_n$.
\end{proof}

This completes the proof of Theorem~\ref{thm:A}.

\subsection{The conjecture of Huber--Shultz--Wetzel} \label{subsec:conjecture}

The following theorem was conjectured by Huber--Shultz--Wetzel~\cite{HSW2018} in 2018. Its proof uses that the matrices $X \in \cX_n$ with $XX^\T = c^2 I$ describe the $(n-1)$-dimensional cubes with side length $c$ that are contained in $\cube_n$.

\begin{theorem} \label{thm:largest}
The Nieuwland constant $f_n$ of the $n$-dimensional cube is the side length of the largest $(n-1)$-dimensional cube contained in the $n$-dimensional unit cube.
\end{theorem}

\begin{proof}
If $\cube_n$ contains an $(n-1)$-dimensional cube $K$, then it also contains the translate $\frac12(K - K)$ of $K$ with center $0$. Hence, it suffices to consider the $(n-1)$-dimensional cubes with center $0$ and side length $c$, which are the sets $X^\T \cube_{n-1}$ for the real $(n-1) \times n$ matrices $X$ with $XX^\T = c^2 I$. The coordinates of the point $X^\T y$ with $y \in \cube_{n-1}$ are the numbers $\langle x_j, y \rangle$, and the maximum of $\lvert \langle x_j, y \rangle \rvert$ over all $y \in \cube_{n-1}$ is $\frac12\lVert x_j \rVert_1$. Therefore, the cube $X^\T \cube_{n-1}$ is contained in $\cube_n$ if and only if $X \in \cX_n$. In this case, all singular values of $X$ are equal to $c$, and hence $c \le \rho_n = f_n$ by Proposition~\ref{prop:optimal}. By Proposition~\ref{prop:triangular}, the value $c = f_n$ is attained.
\end{proof}

The case $n = 3$ of this theorem was proved by Bezdek--Guan--Hujter--Jo\'os~\cite{BGHJ2021} in 2021. For $n = 4$, Shultz~\cite{Shultz2013} proved in 2013 that $f_4$ is the side length of the largest cube.

\section{Uniform prisms over regular polygons} \label{sec:prisms}

In this section, we prove Theorem~\ref{thm:B}. Let $q \ge 12$ be a natural number, which is fixed throughout this section. Let $D \subseteq \RR^2$ be the regular $q$-gon with center $0$ and edges of length $1$, let $P := D \times [-\frac12, \frac12]$ be the uniform prism over $D$, and let $c_q$ be the number on the right side of the formula in Theorem~\ref{thm:B}. Since Nieuwland constants are invariant under similarities, Theorem~\ref{thm:B} is equivalent to the equation $\cN(P) = c_q$.

Let $w$ be the \emph{minimal width} of $D$, which is the smallest distance between two parallel lines that enclose $D$. The shadow of $P$ in the direction of an edge of $D$ is a rectangle with side lengths $w$ and $1$. Suppose that $P$ contains a rectangle with side lengths $cw$ and $c$ for some number $c$. Then the shadow of $P$ in the direction orthogonal to this rectangle contains a shadow of a copy of $cP$, and hence the Nieuwland constant of $P$ is at least $c$. We show that the Nieuwland constant of $P$ is the largest number $c$ with this property, which is similar to Theorem~\ref{thm:largest} for cubes. The position of the corresponding rectangle depends on the parity of $q$. Its sides of length $c$ are contained in the two bases of $P$ if $q$ is even, and they join the two bases if $q$ is odd. This is the reason why there are two formulas in Theorem~\ref{thm:B}.

The main idea for the upper bound is to compare the lateral edges of $P$ with those of a scaled copy of $P$ that passes through a hole in $P$. Both prisms are projected in the direction of the hole onto the plane that contains $D$. Since each image is the Minkowski sum of the image of a base and a segment parallel to the images of the lateral edges, its width in a given direction is the sum of the contributions of the base and of the lateral edges. We consider the directions orthogonal to the edges of $D$. In each of these directions, the contribution of the lateral edges of the copy is called large or small if it is larger or smaller than the contribution of the lateral edges of $P$, respectively. This leads to three cases, in which all contributions are large, contributions of both kinds occur, or all contributions are small. In each case, inequalities from the dual linear program in Theorem~\ref{thm:lp}\ref{thm:lp:b} show that the scaling factor is at most $c_q$.

The proof of Theorem~\ref{thm:B} consists of four components, which are the lower bound for $\cN(P)$ and the upper bounds in the three cases:
\[
c_q
\leby{Proposition~\ref{prop:lower}} \cN(P)
\lebyusing{Propositions~\ref{prop:large}, \ref{prop:both}, \ref{prop:small}}{Theorem~\ref{thm:lp}} c_q .
\]
The lower bound is proved in Section~\ref{subsec:lower}. The upper bounds in the three cases are proved in Sections~\ref{subsec:large}, \ref{subsec:both} and~\ref{subsec:small}, which are independent of each other and only use Lemmas~\ref{lem:formula}, \ref{lem:numbers}, \ref{lem:widths}, \ref{lem:basic} and~\ref{lem:dichotomy} from the preparations in Sections~\ref{subsec:number}, \ref{subsec:projection} and~\ref{subsec:contributions}. The four components are combined in Section~\ref{subsec:proofB}, which contains the proof of Theorem~\ref{thm:B}. The idea of each proof is explained at the beginning of the corresponding section.

The following notation is used in the rest of this section. The plane $\RR^2$ is regarded as the plane in $\RR^3$ spanned by $e_1$ and $e_2$, and hence $D$ is a subset of $P$. A unit vector in $\RR^2$ is called a \emph{normal vector} of $D$ if it is orthogonal to an edge of $D$, and a \emph{diagonal vector} of $D$ if it is parallel to a longest diagonal of $D$. The normal vectors and the diagonal vectors alternate, and the angle between neighboring ones is the angle $\varphi$ in Theorem~\ref{thm:B}. Let $\nu_j$ for $j \in \mathbb{Z}$ be the normal vectors in their cyclic order, so that $\nu_{j+1}$ is obtained from $\nu_j$ by a rotation by the angle $2\varphi$. The vector $\nu_0$ and the orientation of the cyclic order can be chosen freely. Let $d$ be the length of the longest diagonals of $D$, so that $w = d\cos\varphi$. The numbers $\varphi$ and $d$ and an additional coefficient $\lambda$ depend on the parity of $q$ in the following way:
\begin{equation} \label{eq:dw}
\begin{cases}
\varphi = \dfrac{\pi}{q} , \quad d = \dfrac{1}{\sin\varphi} , \quad \lambda := 0 & \text{if $q$ is even}, \\[2.5ex]
\varphi = \dfrac{\pi}{2q} , \quad d = \dfrac{1}{2\sin\varphi} , \quad \lambda := \dfrac{1}{2\cos2\varphi} & \text{if $q$ is odd}.
\end{cases}
\end{equation}
For odd $q$, the coefficient $\lambda$ satisfies $\nu_j = \lambda(\nu_{j-1} + \nu_{j+1})$, and it is used in inequalities that involve a normal vector and its two neighbors. Such inequalities are not needed for even $q$. Moreover, let $\mu_0 := (1 + \lambda)\tan\varphi$. For $u \in \RR^2$, let $\wdth_D(u) := h_D(u) + h_D(-u)$ be the \emph{width} of $D$ in the direction $u$. If $a$ is a diagonal vector whose angle with $u$ is as small as possible, then
\begin{equation} \label{eq:width}
\wdth_D(u) = d\,\langle a, u \rangle \ge w\,\lVert u \rVert_2 ,
\end{equation}
where equality holds if $u$ is a multiple of a normal vector. Finally, for every number $c > 1$, let $\cbar := \sqrt{c^2 - 1}$ and $\gamma := \cbar\sqrt{w^2 - 1}$.

\subsection{The number \texorpdfstring{$c_q$}{c\_q}} \label{subsec:number}

In this subsection, we collect the properties of the number $c_q$ that are needed for the lower and the upper bound. The first lemma characterizes $c_q$ by an equation, and the geometric meaning of both sides of this equation becomes apparent in Section~\ref{subsec:lower}.

\begin{lemma} \label{lem:formula}
The number $c = c_q$ is the only solution $c > 1$ of the equation
\begin{equation} \label{eq:types}
\begin{cases}
w - \sqrt{c^2w^2 - 1} = (c - 1)\tan2\varphi & \text{if $q$ is even}, \\
d - cw = \mu_0\cbar & \text{if $q$ is odd},
\end{cases}
\end{equation}
and it is smaller than $\frac dw$. For $c > c_q$, the left side is smaller than the right side.
\end{lemma}

\begin{proof}
For $c \ge 1$, the left side of Equation~\eqref{eq:types} is a decreasing function of $c$, and the right side is an increasing one. The right side is zero for $c = 1$, and the left side is zero for $c = \frac dw$, because $d^2 = w^2 + 1$ if $q$ is even. Hence, there is exactly one solution $c > 1$, and it has the stated properties. Solving the quadratic equation obtained by squaring Equation~\eqref{eq:types}, we see that it is the number $c_q$ in Theorem~\ref{thm:B}, where $\tan\omega = \tan\varphi + \tan2\varphi = 2\mu_0$ for odd $q$.
\end{proof}

In the proofs of the upper bounds, the assumption $c > c_q$ is only used in the form of the last claim and of the following inequalities, which require that $q \ge 12$.

\begin{lemma} \label{lem:numbers}
Let $c > c_q$. Then $cw + \mu_0\cbar > d$. Moreover, $\gamma^2 > \frac34$ for even $q$ and $\gamma > \frac13$ for odd~$q$.
\end{lemma}

\begin{proof}
Since $cw + \mu_0\cbar$ and $\gamma$ are increasing functions of $c$, it is sufficient to consider $c = c_q$, and to show the first inequality with $\ge$ in place of $>$. For odd $q$, equality holds by Lemma~\ref{lem:formula}. For even $q$, squaring Equation~\eqref{eq:types} yields $c^2w^2 + 2c\cbar > d^2$, and the left side is at most $(cw + \mu_0\cbar)^2$ because $\mu_0 = \frac1w$. By the formulas for $c_q$, the number $\gamma$ is an increasing function of $q$ for each parity, and the other inequalities follow from the cases $q = 12$ and $q = 13$.
\end{proof}

\subsection{The lower bound} \label{subsec:lower}

In this subsection, we prove the inequality $c_q \le \cN(P)$ by constructing a rectangle with side lengths $c_qw$ and $c_q$ in $P$. Since $P$ contains a rectangular box of height $1$ over every rectangle in $D$, the idea is to construct a suitable rectangle in $D$. Two sides of this rectangle are parallel to two opposite edges of $D$ if $q$ is even, and they are orthogonal to a longest diagonal of $D$ if $q$ is odd. The distances of these sides from the edges or from the endpoints of the diagonal are determined by Equation~\eqref{eq:types}.

The following lemma reduces the lower bound to the construction of a rectangle in $P$.

\begin{lemma} \label{lem:rectangle}
Suppose that $P$ contains a rectangle with side lengths $cw$ and $c$ for some $c > 0$. Then the Nieuwland constant of $P$ is at least $c$.
\end{lemma}

\begin{proof}
Let $t$ be a unit vector orthogonal to the given rectangle. Since the shadow of $P$ in the direction of an edge of $D$ is a rectangle with side lengths $w$ and $1$, there is a rotation $g \in SO(3)$ such that $c\,\pi_t(gP)$ is a translate of the shadow of the given rectangle, which is contained in $\pi_t(P)$. Hence, the Nieuwland function of $P$ is at least $c$ at the position $(g, t)$.
\end{proof}

The next lemma provides suitable rectangles in $D$, which depend on a parameter $\eta$.

\begin{lemma} \label{lem:rectanglesD}
Let $0 < \eta < 2\sin\varphi$. If $q$ is even, then $D$ contains a rectangle with side lengths $1 + \eta\cot2\varphi$ and $w - \eta$. If $q$ is odd, then $D$ contains a rectangle with side lengths $\frac{\eta}{\mu_0}$ and $d - \eta$.
\end{lemma}

\begin{proof}
Let $q$ be even. Since the exterior angles of $D$ are equal to $2\varphi$ and $\frac\eta2 < \sin2\varphi$, the chord of $D$ that is parallel to an edge and has distance $\frac\eta2$ from this edge has length $1 + \eta\cot2\varphi$. This chord and the corresponding chord at the opposite edge are opposite sides of a rectangle in $D$, whose other sides have length $w - \eta$.

Let $q$ be odd. The two edges of $D$ at an endpoint of a longest diagonal make the angles $\frac\pi2 - \varphi$ and $\frac\pi2 - 3\varphi$ with this diagonal. Since $\frac\eta2 < \sin\varphi$, the chord of $D$ that is orthogonal to the diagonal and has distance $\frac\eta2$ from this endpoint has length $\frac\eta2(\cot\varphi + \cot3\varphi) = \frac{\eta}{\mu_0}$. By symmetry, this chord and the corresponding chord at the other endpoint are opposite sides of a rectangle in $D$, whose other sides have length $d - \eta$.
\end{proof}

For a suitable value of $\eta$, these two lemmas yield the lower bound.

\begin{proposition} \label{prop:lower}
The Nieuwland constant of $P$ is at least $c_q$.
\end{proposition}

\begin{figure}[ht]
\centering
\begin{tikzpicture}[scale=1.4]
\begin{scope}
\fill[gray!25] (-0.600,1.107) -- (0.600,1.107) -- (0.600,-1.107) -- (-0.600,-1.107) -- cycle;
\draw (-0.600,1.107) -- (0.600,1.107) -- (0.600,-1.107) -- (-0.600,-1.107) -- cycle;
\draw[thick] (0.500,1.207) -- (1.207,0.500) -- (1.207,-0.500) -- (0.500,-1.207) -- (-0.500,-1.207) -- (-1.207,-0.500) -- (-1.207,0.500) -- (-0.500,1.207) -- cycle;
\node at (0,0) {\scriptsize $\sqrt{c_q^2w^2 - 1}$};
\node[above] at (0,1.230) {$c_q$};
\end{scope}
\begin{scope}[xshift=4.4cm]
\fill[gray!25] (-0.350,1.048) -- (0.072,1.048) -- (0.072,-1.048) -- (-0.350,-1.048) -- cycle;
\draw (-0.350,1.048) -- (0.072,1.048) -- (0.072,-1.048) -- (-0.350,-1.048) -- cycle;
\draw[thick] (-0.256,1.123) -- (-1.038,0.500) -- (-1.038,-0.500) -- (-0.256,-1.123) -- (0.718,-0.901) -- (1.152,0.000) -- (0.718,0.901) -- cycle;
\draw[dashed] (-0.256,1.123) -- (-0.256,-1.123);
\node[right] at (0.072,0) {$c_qw$};
\node[above] at (0.02,1.130) {$\sqrt{c_q^2 - 1}$};
\end{scope}
\end{tikzpicture}
\caption{The rectangles in $D$ in the proof of Proposition~\ref{prop:lower} for even $q$ (left) and for odd $q$ (right, with a longest diagonal). For better visibility, the figure shows the cases $q = 8$ and $q = 7$, and the distances between the rectangles and the two ends of $D$ are enlarged.}
\label{fig:rectangles}
\end{figure}
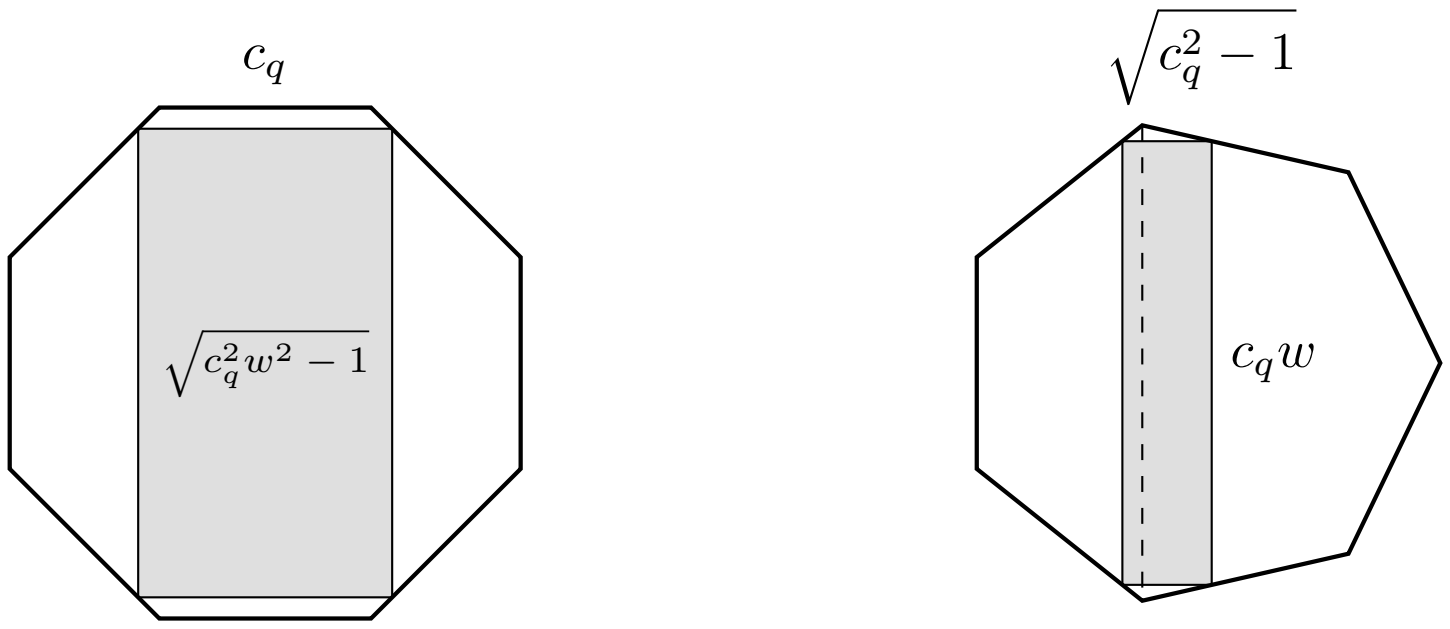

\begin{proof}
Let $\eta$ be the value of the two sides of Equation~\eqref{eq:types} for $c = c_q$. It is smaller than the value of the left side for $c = 1$, and hence $0 < \eta < 2\sin\varphi$. By Lemma~\ref{lem:rectanglesD} and Equation~\eqref{eq:types}, $D$ contains a rectangle with side lengths $c_q$ and $\sqrt{c_q^2w^2 - 1}$ if $q$ is even, and a rectangle with side lengths $c_qw$ and $\sqrt{c_q^2 - 1}$ if $q$ is odd. These rectangles are shown in Figure~\ref{fig:rectangles}.

If $D$ contains a rectangle with side lengths $r_1$ and $r_2$, then $P$ contains a rectangular box with side lengths $r_1$, $r_2$ and $1$, and hence also a rectangle with side lengths $r_1$ and $\sqrt{r_2^2 + 1}$, whose sides of length $r_1$ are contained in the two bases of $P$. For both parities of $q$, it follows that $P$ contains a rectangle with side lengths $c_qw$ and $c_q$, and Lemma~\ref{lem:rectangle} proves the claim.
\end{proof}

\subsection{Projection onto the plane of the base} \label{subsec:projection}

The proof of the upper bound begins with the projection onto the plane $\RR^2$, which contains $D$. In this subsection, a position of $P$ is described by two vectors and a matrix in this plane. For a unit vector $t \in \RR^3$ with $t \notin \RR^2$, let $\pr_t \colon \RR^3 \to \RR^2$ be the linear map that maps $t$ to $0$ and is the identity on $\RR^2$. Two points of $\RR^3$ have the same image under $\pr_t$ if and only if they have the same shadow in the direction $t$, and hence shadows can be replaced by images under $\pr_t$.

The following lemma describes a position $(g, t)$ by means of this map.

\begin{lemma} \label{lem:projection}
Let $(g, t)$ be a position with $t \notin \RR^2$, and suppose that the Nieuwland function of $P$ is at least $c$ at this position for some $c > 0$. Let $s := \pr_t(e_3)$ and $s' := \pr_t(ge_3)$, and let $S$ be the $2 \times 2$ matrix with $Sp = \pr_t(gp)$ for every $p \in \RR^2$. Then,
\begin{equation} \label{eq:gram}
\lVert S^\T u \rVert_2^2 = \lVert u \rVert_2^2 + \langle s, u \rangle^2 - \langle s', u \rangle^2 \qquad \text{for every } u \in \RR^2 ,
\end{equation}
and there is a vector $z' \in \RR^2$ such that
\begin{equation} \label{eq:planar}
c\,h_D(S^\T u) + \langle z', u \rangle + \tfrac12c\,\lvert \langle s', u \rangle \rvert \le h_D(u) + \tfrac12\lvert \langle s, u \rangle \rvert
\quad \text{for every } u \in \RR^2 .
\end{equation}
\end{lemma}

\begin{proof}
The maps $\pr_t$ and $\pr_t \circ g$ are given by the $2 \times 3$ matrices $(I \mid s)$ and $(S \mid s') = (I \mid s)\,g$. Since $g$ is orthogonal, it follows that $SS^\T + s's'^\T = I + ss^\T$, which implies Equation~\eqref{eq:gram}. At a vector $u \in \RR^2$, the support functions of $\pr_t(P)$ and $\pr_t(gP)$ take the values $h_D(u) + \frac12\lvert \langle s, u \rangle \rvert$ and $h_D(S^\T u) + \frac12\lvert \langle s', u \rangle \rvert$. By assumption, there is a vector $z' \in \RR^2$ such that $c\pr_t(gP) + z' \subseteq \pr_t(P)$, and comparing the support functions of these two sets, we obtain Equation~\eqref{eq:planar}.
\end{proof}

The vectors $s$ and $cs'$ describe the images of the lateral edges of $P$ and of its scaled copy, and the matrix $S$ describes the image of the base of the copy. No other information on the position is needed for the upper bound. From now on until the end of Section~\ref{subsec:small}, we fix a number $c > 1$, vectors $s, s', z' \in \RR^2$ and a $2 \times 2$ matrix $S$ that satisfy Equations~\eqref{eq:gram} and~\eqref{eq:planar}, and we have to show that $c \le c_q$. Let $\delta := cs' - s$ be the difference between the lateral edges of the scaled copy and those of $P$. Since Equations~\eqref{eq:gram} and~\eqref{eq:planar} do not change if $s$ or $s'$ is replaced by its negative, the signs of these two vectors can be chosen freely, and $\delta$ changes accordingly.

The vector $z'$ is unknown, but it cancels if Equation~\eqref{eq:planar} is added for several vectors $u$ with sum zero. In this way, we obtain the upper bounds in Theorem~\ref{thm:lp}\ref{thm:lp:b}, expressed by vectors in the plane. The following lemma contains the inequality for two vectors $u$ and $-u$, an estimate for the lengths in Equation~\eqref{eq:gram}, and a first upper bound for $c$.

\begin{lemma} \label{lem:widths}
The objects $c$, $s$, $s'$, $S$ and $\delta$ have the following properties.
\begin{enumerate}
\item \label{lem:widths:a} Every vector $u \in \RR^2$ satisfies
\[
cw\lVert S^\T u \rVert_2 + c\,\lvert \langle s', u \rangle \rvert
\le c\wdth_D(S^\T u) + c\,\lvert \langle s', u \rangle \rvert
\le \wdth_D(u) + \lvert \langle s, u \rangle \rvert .
\]
\item \label{lem:widths:b} Every vector $u \in \RR^2$ satisfies $\lVert S^\T u \rVert_2^2 \ge \lVert u \rVert_2^2 - \langle \delta, u \rangle^2/\cbar^2$. In particular, $\lVert S^\T u \rVert_2 \ge \lVert u \rVert_2$ if $u$ is orthogonal to $\delta$.
\item \label{lem:widths:c} The number $c$ is at most $\frac dw$. In particular, $\cbar \le \tan\varphi$ and $\gamma < 1$.
\end{enumerate}
\end{lemma}

\begin{proof}
\ref{lem:widths:a} The first inequality follows from Equation~\eqref{eq:width}, and the second one is obtained by adding Equation~\eqref{eq:planar} for $u$ and $-u$.

\noindent \ref{lem:widths:b} Since $\langle s, u \rangle = c\langle s', u \rangle - \langle \delta, u \rangle$, Equation~\eqref{eq:gram} shows that $\lVert S^\T u \rVert_2^2 - \lVert u \rVert_2^2$ is the value of $\cbar^2r^2 - 2c\langle \delta, u \rangle r + \langle \delta, u \rangle^2$ at $r = \langle s', u \rangle$. The minimum of this polynomial is $-\langle \delta, u \rangle^2/\cbar^2$.

\noindent \ref{lem:widths:c} Let $u$ be a unit vector orthogonal to $\delta$. Then $\langle s, u \rangle = c\langle s', u \rangle$, and \ref{lem:widths:a} and~\ref{lem:widths:b} yield $cw \le \wdth_D(u) \le d$. Hence, $c \le \frac dw = \frac{1}{\cos\varphi}$, which implies that $\cbar \le \tan\varphi$, and $\gamma < \cbar w \le w\tan\varphi \le 1$ by Equation~\eqref{eq:dw}.
\end{proof}

\subsection{Large and small contributions} \label{subsec:contributions}

In this subsection, we compare the contributions of the lateral edges of the copy with those of the lateral edges of $P$ in the directions orthogonal to the edges of $D$. These directions are suggested by the lower bound, because the rectangles in $D$ constructed in Section~\ref{subsec:lower} have their vertices on edges of $D$. In the direction of a normal vector $\nu_j$, the lateral edges contribute $\lvert \langle s, \nu_j \rangle \rvert$ to the width of the image of $P$ and $c\,\lvert \langle s', \nu_j \rangle \rvert$ to the width of the image of the scaled copy. In the following definition, these numbers are multiplied by $w$, which simplifies the statements below, and they are given with signs.

\begin{definition} \label{def:contributions}
For $j \in \mathbb{Z}$, the \emph{contributions} of the lateral edges of $P$ and of its scaled copy in the direction $\nu_j$ are the numbers
\[
x_j := w\langle s, \nu_j \rangle
\qquad \text{and} \qquad
y_j := cw\langle s', \nu_j \rangle .
\]
The contribution $y_j$ is called \emph{large} if $\lvert y_j \rvert > \lvert x_j \rvert$, and it is called \emph{small} if $\lvert y_j \rvert < \lvert x_j \rvert$.
\end{definition}

Since $\nu_{j-1} + \nu_{j+1} = 2\cos2\varphi\,\nu_j$, the contributions for neighboring normal vectors satisfy
\begin{equation} \label{eq:neighbors}
x_{j-1} + x_{j+1} = 2\cos2\varphi\,x_j
\qquad \text{and} \qquad
y_{j-1} + y_{j+1} = 2\cos2\varphi\,y_j .
\end{equation}
Moreover, let
\begin{equation} \label{eq:maxima}
\hat x_j := \max(\lvert x_j \rvert, \lambda\lvert x_{j-1} \rvert, \lambda\lvert x_{j+1} \rvert)
\enspace \text{and} \enspace
\hat y_j := \max(\lvert y_j \rvert, \lambda\lvert y_{j-1} \rvert, \lambda\lvert y_{j+1} \rvert) .
\end{equation}
For even $q$, the coefficient $\lambda$ is zero, and hence $\hat x_j = \lvert x_j \rvert$ and $\hat y_j = \lvert y_j \rvert$. For odd $q$, the numbers $\hat x_j$ and $\hat y_j$ replace $\lvert x_j \rvert$ and $\lvert y_j \rvert$ in an inequality for three vectors, which follows from Equation~\eqref{eq:planar} for the outward normal vectors of an edge of $D$ and of the two edges at the opposite vertex. The next lemma contains the resulting inequalities.

\begin{lemma} \label{lem:basic}
Let $j \in \mathbb{Z}$, and let $\Delta$ be one of the numbers $\lvert y_j \rvert - \lvert x_j \rvert$ and $\hat y_j - \hat x_j$. Then $\Delta \le w^2$, and
\begin{gather}
cw\lVert S^\T\nu_j \rVert_2 \le w - \frac{\Delta}{w} , \label{eq:linear} \\
2\Delta - \frac{\Delta^2}{w^2} \le y_j^2 - c^2x_j^2 - \cbar^2w^2 . \label{eq:square}
\end{gather}
\end{lemma}

\begin{proof}
For $\Delta = \lvert y_j \rvert - \lvert x_j \rvert$, Equation~\eqref{eq:linear} is Lemma~\ref{lem:widths}\ref{lem:widths:a} for $u = \nu_j$. If $q$ is even, then the other value of $\Delta$ is the same.

Let $q$ be odd and $\Delta = \hat y_j - \hat x_j$. After replacing $\nu_j$ by $-\nu_j$ if necessary, $\nu_j$ is the outward normal vector of an edge of $D$, and $-\nu_{j-1}$ and $-\nu_{j+1}$ are the outward normal vectors of the two edges at the opposite vertex $v$. The vectors $\nu_j$, $-\lambda\nu_{j-1}$ and $-\lambda\nu_{j+1}$ have sum zero, and the values of $h_D$ at these vectors have the sum $h_D(\nu_j) - \langle v, \nu_j \rangle = w$. Since $h_D$ is subadditive, its values at the images of these vectors under $S^\T$ have a sum of at least $\wdth_D(S^\T\nu_j) \ge w\lVert S^\T\nu_j \rVert_2$. Equation~\eqref{eq:linear} follows by adding Equation~\eqref{eq:planar} for the three vectors, because $\lvert r_1 + r_2 \rvert + \lvert r_1 \rvert + \lvert r_2 \rvert = 2\max(\lvert r_1 + r_2 \rvert, \lvert r_1 \rvert, \lvert r_2 \rvert)$ for all real numbers $r_1$ and $r_2$.

Equation~\eqref{eq:linear} implies that $\Delta \le w^2$. By Equation~\eqref{eq:gram}, the square of its left side is $c^2w^2 + c^2x_j^2 - y_j^2$, and Equation~\eqref{eq:square} follows by squaring.
\end{proof}

These inequalities imply in particular that $\lvert y_j \rvert$ cannot be close to $1$.

\begin{lemma} \label{lem:dichotomy}
For every $j \in \mathbb{Z}$, the contribution $y_j$ is either large or small. If $y_j$ is large, then $\lvert y_j \rvert \ge 1 + \gamma$ and $\lvert y_j \rvert > c\,\lvert x_j \rvert$. If $y_j$ is small, then $\lvert y_j \rvert \le 1 - \gamma$.
\end{lemma}

\begin{proof}
Let $\Delta := \lvert y_j \rvert - \lvert x_j \rvert$. Then $y_j^2 - c^2x_j^2 \le \Delta(2\lvert y_j \rvert - \Delta)$, and Equation~\eqref{eq:square} shows that $\Delta \ne 0$. If $\Delta > 0$, then dividing by $\Delta$ gives
\[
2\lvert y_j \rvert \ge 2 + \Bigl(1 - \frac{1}{w^2}\Bigr)\Delta + \frac{\cbar^2w^2}{\Delta} \ge 2 + 2\gamma .
\]
If $\Delta < 0$, then these inequalities are reversed, and it follows that $2\lvert y_j \rvert \le 2 - 2\gamma$. Finally, if $\Delta > 0$, then Equation~\eqref{eq:linear} yields $\lVert S^\T\nu_j \rVert_2 < 1$, and Equation~\eqref{eq:gram} implies that $\lvert y_j \rvert > c\,\lvert x_j \rvert$.
\end{proof}

\subsection{Large contributions only} \label{subsec:large}

In this subsection, we prove the upper bound in the case that all contributions $y_j$ are large in the sense of Definition~\ref{def:contributions}. For odd $q$, this case contains the position that yields the lower bound, in which the hole is almost parallel to the bases of $P$, and hence all estimates have to be sharp near this position. The idea is to combine the inequalities for two neighboring normal vectors into an inequality for a vector $b$ between them that is orthogonal to $\delta$. In the direction $b$, the lateral edges of $P$ and of its scaled copy have the same contribution, and $\lVert S^\T b \rVert_2 \ge \lVert b \rVert_2$ by Lemma~\ref{lem:widths}\ref{lem:widths:b}. In the resulting inequality, the length of $\delta$ can be replaced by $\cbar$.

\begin{lemma} \label{lem:combination}
Let $\nu_0$ and $\nu_1$ be neighboring normal vectors, and suppose that $y_0 > x_0 \ge 0 \ge x_1 > y_1$. Then $cw + \mu_0\cbar \le d$.
\end{lemma}

\begin{proof}
Let $a$ be the diagonal vector between $\nu_0$ and $\nu_1$, and let $a^*$ be the unit vector orthogonal to $a$ such that the vectors $u_0 := \nu_0/\cos\varphi$ and $u_1 := \nu_1/\cos\varphi$ are equal to $a + \tan\varphi\,a^*$ and $a - \tan\varphi\,a^*$. Since $w\langle \delta, \nu_0 \rangle = y_0 - x_0 > 0$ and $w\langle \delta, \nu_1 \rangle = y_1 - x_1 < 0$, the vector $\delta$ is a positive multiple of $a^* - ra$ for some number $r$ with $\lvert r \rvert < \tan\varphi$. Hence, $b := a + ra^*$ is orthogonal to $\delta$, and $b = \xi_0u_0 + \xi_1u_1$ for the positive numbers with $\xi_0 + \xi_1 = 1$ and $\xi_0 - \xi_1 = r/\tan\varphi$.

By Equations~\eqref{eq:neighbors} and~\eqref{eq:maxima}, the signs of the contributions imply that $\hat y_0 - \hat x_0 = w\langle \delta, \nu_0 - \lambda\nu_1 \rangle$ and $\hat y_1 - \hat x_1 = w\langle \delta, \lambda\nu_0 - \nu_1 \rangle$. By adding $\xi_0$ and $\xi_1$ times Equation~\eqref{eq:linear} for these two numbers, divided by $\cos\varphi$, we obtain
\begin{equation} \label{eq:sum}
cw\bigl(\xi_0\lVert S^\T u_0 \rVert_2 + \xi_1\lVert S^\T u_1 \rVert_2\bigr) + \mu\lVert \delta \rVert_2 \le d ,
\end{equation}
where $\mu$ is given by $\mu\lVert b \rVert_2 = \mu_0 - (1 - \lambda)r^2/\tan\varphi \ge 0$.

We claim that $cw\lVert b \rVert_2 + \mu\cbar \le d$. Let $\kappa := \lVert \delta \rVert_2/\cbar$. By the triangle inequality and Lemma~\ref{lem:widths}\ref{lem:widths:b}, the sum in parentheses in Equation~\eqref{eq:sum} is at least $\lVert S^\T b \rVert_2 \ge \lVert b \rVert_2$, which proves the claim for $\kappa \ge 1$. If $\kappa < 1$, then Lemma~\ref{lem:widths}\ref{lem:widths:b} yields
\[
\lVert S^\T u_j \rVert_2 \ge \sqrt{\lVert u_j \rVert_2^2 - \kappa^2\,\frac{\langle \delta, u_j \rangle^2}{\lVert \delta \rVert_2^2}} \ge (1 - \kappa)\lVert u_j \rVert_2 + \kappa\,\frac{\langle b, u_j \rangle}{\lVert b \rVert_2} \qquad \text{for } j = 0, 1 ,
\]
because $b$ is orthogonal to $\delta$ and the square root is a concave function of $\kappa \in [0, 1]$. Since $w\lVert u_j \rVert_2 = d$ and $c > 1$, Equation~\eqref{eq:sum} yields $\kappa(cw\lVert b \rVert_2 + \mu\cbar) \le \kappa d$, and the claim follows.

As $\lVert b \rVert_2^2 = 1 + r^2$ and $\cbar \le \tan\varphi$ by Lemma~\ref{lem:widths}\ref{lem:widths:c}, an elementary calculation shows that $cw\lVert b \rVert_2 + \mu\cbar$ is at least $cw + \mu_0\cbar$.
\end{proof}

If all contributions are large, then there are neighboring normal vectors with these signs.

\begin{proposition} \label{prop:large}
If all contributions $y_j$ are large, then $c \le c_q$.
\end{proposition}

\begin{proof}
Suppose that all contributions are large and that $c > c_q$. Since the negative of a normal vector is a normal vector, there are neighboring normal vectors, say $\nu_0$ and $\nu_1$, such that $y_0$ and $y_1$ have different signs. We claim that $x_0x_1 \le 0$. Otherwise, we may assume that $\lvert x_0 \rvert \ge \lvert x_1 \rvert$, and Lemma~\ref{lem:dichotomy} yields $c\,\lvert x_0 - x_1 \rvert < c\,\lvert x_0 \rvert < \lvert y_0 \rvert$. Since $\gamma > \frac13$ by Lemma~\ref{lem:numbers}, it follows that
\[
(y_0 - y_1)^2 - c^2(x_0 - x_1)^2 > (\lvert y_0 \rvert + \lvert y_1 \rvert)^2 - y_0^2 \ge 3(1 + \gamma)^2 > 4 .
\]
By Equation~\eqref{eq:gram} for $u = \nu_0 - \nu_1$ and Lemma~\ref{lem:widths}\ref{lem:widths:c}, however, the left side is at most $c^2w^2\lVert \nu_0 - \nu_1 \rVert_2^2 \le 4d^2\sin^2\varphi \le 4$. Hence, we can choose the signs of $s'$ and $s$ such that $y_0 > x_0 \ge 0 \ge x_1 > y_1$, and the inequality in Lemma~\ref{lem:combination} contradicts Lemma~\ref{lem:numbers}.
\end{proof}

\subsection{Contributions of both kinds} \label{subsec:both}

In this subsection, we prove the upper bound in the case that some of the contributions $y_j$ are large and others are small. We begin with odd $q$. If $c > c_q$, then the inequalities in Lemma~\ref{lem:basic} imply that some large contribution is followed by three small ones. The idea is that the large contribution is a linear combination of the small ones by Equation~\eqref{eq:neighbors}, and this yields an upper bound for it that contradicts Lemma~\ref{lem:dichotomy}.

\begin{lemma} \label{lem:bothodd}
Let $q$ be odd. If there are contributions of both kinds, then $\gamma \le \frac13$.
\end{lemma}

\begin{proof}
Suppose that $\gamma > \frac13$, so that $1 + \gamma > 2(1 - \gamma)$. Among all small contributions, let $y_j$ be one with maximal $\lvert x_j \rvert$. Since the right side of Equation~\eqref{eq:square} is negative, it follows for $\Delta = \hat y_j - \hat x_j$ that $\hat y_j < \hat x_j$. If $\hat x_j$ were equal to $\lambda\lvert x_i \rvert > \lvert x_j \rvert$ for a neighbor $i = j \pm 1$, then $\lambda\lvert y_i \rvert \le \hat y_j < \lambda\lvert x_i \rvert$ would imply that $y_i$ is small, contradicting the choice of $j$. Therefore, $\hat x_j = \lvert x_j \rvert$, and as in the proof of Lemma~\ref{lem:dichotomy}, Equation~\eqref{eq:square} yields $\hat y_j \le 1 - \gamma$. Since $\lambda > \frac12$, the absolute values of $y_{j-1}$ and $y_{j+1}$ are smaller than $2(1 - \gamma) < 1 + \gamma$, so that these contributions are also small.

Hence, there are three successive small contributions, and since not all contributions are small, we may assume that $y_0$ is large and that $y_1$, $y_2$ and $y_3$ are small. Since $y_0 = 2\cos2\varphi\,y_1 - y_2$ and $\lvert y_0 \rvert > 2(1 - \gamma)$, the numbers $y_1$ and $y_2$ have different signs. As $y_3 = 2\cos2\varphi\,y_2 - y_1$, this implies that $\lvert y_0 \rvert \le 2\cos2\varphi\,\lvert y_3 \rvert < 2(1 - \gamma)$, which is a contradiction.
\end{proof}

For even $q$, the case of contributions of both kinds contains the position that yields the lower bound, in which the hole is almost orthogonal to the bases of $P$. In this position, $s$ is parallel to a normal vector $\nu$, and $s'$ is orthogonal to $\nu$. The idea is to combine the inequalities for two vectors $b_+$ and $b_-$ on the two sides of $\nu$ into an inequality for a vector that is orthogonal to $s'$.

\begin{lemma} \label{lem:twovectors}
Let $\nu \in \RR^2$ be a unit vector, and let $b_+, b_- \in \RR^2$ be vectors such that $\langle b_\pm, \nu \rangle = 1$, $\langle s, b_\pm \rangle \ge 0$ and $\langle s', b_- \rangle < 0 < \langle s', b_+ \rangle$. Then $b = b_+$ or $b = b_-$ satisfies
\begin{equation} \label{eq:twovectors}
\sqrt{c^2w^2 - 1} + c\,\lvert \langle s', b \rangle \rvert \le \wdth_D(b) .
\end{equation}
\end{lemma}

\begin{proof}
There are positive numbers $\xi_+$ and $\xi_-$ with sum $1$ such that the vector $u := \xi_+b_+ + \xi_-b_-$ is orthogonal to $s'$. Since $\lVert u \rVert_2 \ge \langle u, \nu \rangle = 1$, Equation~\eqref{eq:gram} and the Cauchy--Schwarz inequality yield
\begin{equation} \label{eq:schwarz}
cw\lVert S^\T u \rVert_2 \ge cw\sqrt{1 + \langle s, u \rangle^2} \ge \sqrt{c^2w^2 - 1} + \langle s, u \rangle .
\end{equation}
On the other hand, by the triangle inequality and Lemma~\ref{lem:widths}\ref{lem:widths:a}, the left side is at most
\[
\langle s, u \rangle + \xi_+\bigl(\wdth_D(b_+) - c\,\lvert \langle s', b_+ \rangle \rvert\bigr) + \xi_-\bigl(\wdth_D(b_-) - c\,\lvert \langle s', b_- \rangle \rvert\bigr) .
\]
Hence, at least one of the two numbers in parentheses is not smaller than $\sqrt{c^2w^2 - 1}$.
\end{proof}

For even $q$, this lemma is applied to a normal vector $\nu$ whose contribution is small. The following lemma provides suitable vectors on both sides of $\nu$ that do not satisfy Equation~\eqref{eq:twovectors} if $c > c_q$. They are multiples of the neighbors of $\nu$, or they are orthogonal to $s$.

\begin{lemma} \label{lem:neighbor}
Let $q$ be even, and suppose that $c > c_q$. Let $\nu_1$ and $\nu_2$ be neighboring normal vectors such that $y_1$ is small, $y_2$ is large, and $x_1, y_2 > 0$. Then the segment between $\nu_1$ and $\nu_2/\cos2\varphi$ contains a vector $b$ with $\langle s, b \rangle \ge 0$ and $\langle s', b \rangle > 0$ that does not satisfy Equation~\eqref{eq:twovectors}.
\end{lemma}

\begin{proof}
We first show that $\langle s', \nu_2 \rangle > \sin2\varphi$. Otherwise, $\langle s', \nu_2 \rangle = \sin\alpha$ for some angle $0 < \alpha \le 2\varphi$. As in Equation~\eqref{eq:schwarz}, it follows that $cw\lVert S^\T\nu_2 \rVert_2 \ge \sqrt{c^2w^2 - 1}\,\cos\alpha + \lvert \langle s, \nu_2 \rangle \rvert$, and Lemma~\ref{lem:widths}\ref{lem:widths:a} yields
\[
\sqrt{c^2w^2 - 1}\,\cos\alpha + c\sin\alpha \le w .
\]
The left side is a concave function of $\alpha$, which is larger than $w$ for $\alpha = 2\varphi$ by Lemma~\ref{lem:formula} and also for $\sin\alpha = \frac{1}{cw}$. This is a contradiction, because $\sin\alpha = \frac{y_2}{cw} > \frac{1}{cw}$ by Lemma~\ref{lem:dichotomy}.

For a vector $b$ on the segment in the lemma, let $r := \lVert b - \nu_1 \rVert_2 \le \tan2\varphi$ and $y := c\langle s', b \rangle$. Equation~\eqref{eq:width} yields $\wdth_D(b) = w + r$. Hence, it is sufficient to find such a vector with $\langle s, b \rangle \ge 0$ and $y \ge r + (c - 1)\tan2\varphi$, because it does not satisfy Equation~\eqref{eq:twovectors} by Lemma~\ref{lem:formula}. If $x_2 \ge 0$, then $b := \nu_2/\cos2\varphi$ has these properties, because $\langle s', b \rangle > \tan2\varphi = r$.

If $x_2 < 0$, let $b$ be the vector on the segment that is orthogonal to $s$. Since $\lvert y_1 \rvert \le 1 - \gamma$ and $\langle s', \nu_2 \rangle > \sin2\varphi$, the number $y - r$ is larger than $-(1 - \gamma)\tan\varphi$. If it were also smaller than $(c - 1)\tan2\varphi$, then an elementary calculation with $\gamma^2 > \frac34$ would show that the inequality
\[
c^2(1 + r^2) - y^2 = c^2\lVert S^\T b \rVert_2^2 \le \bigl(1 - (y - r)\tan\varphi\bigr)^2
\]
does not hold. However, this inequality follows from Equation~\eqref{eq:gram} and Lemma~\ref{lem:widths}\ref{lem:widths:a}.
\end{proof}

The upper bound for contributions of both kinds follows from the last three lemmas.

\begin{proposition} \label{prop:both}
If some of the contributions $y_j$ are large and others are small, then $c \le c_q$.
\end{proposition}

\begin{proof}
For odd $q$, the claim follows from Lemmas~\ref{lem:bothodd} and~\ref{lem:numbers}. Let $q$ be even, and suppose that $c > c_q$. There are neighboring normal vectors, say $\nu_0$ and $\nu_1$, such that $y_0$ is large and $y_1$ is small. By Equation~\eqref{eq:neighbors} and Lemma~\ref{lem:dichotomy}, the number $y_0 + y_2 = 2\cos2\varphi\,y_1$ has absolute value at most $2(1 - \gamma)$, whereas $\lvert y_0 \rvert \ge 1 + \gamma$. Since $\gamma > \frac12$ by Lemma~\ref{lem:numbers}, it follows that $y_2$ is also large, and that $y_0$ and $y_2$ have different signs. We choose the signs of $s'$ and $s$ such that $y_0 < 0 < y_2$ and $x_1 > 0$. Then Lemma~\ref{lem:neighbor} provides a vector $b_+$ for $\nu_1$ and $\nu_2$, and, with $-s'$ in place of $s'$, a vector $b_-$ for $\nu_1$ and $\nu_0$. Since the inner products of $b_+$ and $b_-$ with $\nu_1$ are equal to $1$, this contradicts Lemma~\ref{lem:twovectors}.
\end{proof}

\subsection{Small contributions only} \label{subsec:small}

In this subsection, we prove the upper bound in the case that all contributions $y_j$ are small. Then $s$ and $s'$ are short, so that the hole is almost parallel to the lateral edges of both prisms if $q$ is large. The idea is that an edge of the base of the copy has to fit near a vertex of $D$, where the image of $P$ is too narrow. The following lemma makes this idea precise, and it does not require that the contributions are small.

\begin{lemma} \label{lem:edge}
The vectors $s'$ and $\delta$ satisfy
\begin{equation} \label{eq:edge}
1 - \lVert s' \rVert_2^2 \le \sin^2\varphi + \Bigl(\lVert \delta \rVert_2 + 2d\sin\varphi\,\frac{\tan^2\varphi - \cbar^2}{\tan^2\varphi + \cbar^2}\Bigr)^2 .
\end{equation}
\end{lemma}

\begin{proof}
Let $b = a + ra^*$ be a vector orthogonal to $\delta$, where $a$ is a diagonal vector, $a^*$ is a unit vector orthogonal to $a$, and $0 \le r \le \tan\varphi$. Let $\beta := c\,S^\T b$ and $r' := \sqrt{c^2(1 + r^2) - 1}$. Since $\langle s, b \rangle = c\langle s', b \rangle$, Lemma~\ref{lem:widths} and Equation~\eqref{eq:width} yield $\lVert \beta \rVert_2^2 \ge c^2\lVert b \rVert_2^2 = 1 + r'^2$ and $\wdth_D(\beta) \le \wdth_D(b) = d$. After replacing $b$ by $-b$ if necessary, there is an edge of $D$ with endpoints $v_1$ and $v_2$ whose outward normal vector $\nu$ makes an angle of at most $\varphi$ with $\beta$. By Equation~\eqref{eq:width} and an elementary calculation, it follows that $r < r' \le \tan\varphi$, $\lvert \langle v_1 - v_2, \beta \rangle \rvert \le \sin\varphi$ and $\langle \nu, \beta \rangle \ge \cos\varphi + r'\sin\varphi$.

For $p \in D$, let $p' := c\,Sp + z'$ be the corresponding point of the image of the scaled copy. Since $\lvert \langle s, u \rangle \rvert - c\,\lvert \langle s', u \rangle \rvert \le \lvert \langle \delta, u \rangle \rvert$ for every $u \in \RR^2$, Equation~\eqref{eq:planar} shows that $p'$ is the sum of a point of $D$ and a vector $\xi\delta$ with $\lvert \xi \rvert \le \frac12$. Let $v_0$ be the vertex of $D$ at which the function $\langle \cdot, b \rangle$ attains its maximum, and let $b^*$ be a unit vector orthogonal to $b$. The outward normal vectors of the two edges at $v_0$ make angles of at least $\varphi - \tau$ with $b$, where $\tan\tau = r$. Since $\delta$ is orthogonal to $b$, it follows that
\[
\lvert \langle p' - v_0, b^* \rangle \rvert \le \tfrac12\lVert \delta \rVert_2 + \frac{\langle v_0 - p', b \rangle}{\sin\varphi - r\cos\varphi} \qquad \text{for every } p \in D .
\]
The midpoint $m$ of the edge satisfies $m - w\nu \in D$, and hence $\langle v_0 - m', b \rangle$ is at most $\wdth_D(b) - w\langle \nu, \beta \rangle \le d\sin\varphi\,(\sin\varphi - r'\cos\varphi)$. By adding the inequalities for $p = v_1$ and $p = v_2$, we see that the component of $c\,S(v_1 - v_2)$ in the direction $b^*$ has absolute value at most
\[
\lVert \delta \rVert_2 + 2d\sin\varphi\,\frac{\tan\varphi - r'}{\tan\varphi - r} \le \lVert \delta \rVert_2 + 2d\sin\varphi\,\frac{\tan^2\varphi - \cbar^2}{\tan^2\varphi + \cbar^2} ,
\]
where the inequality follows from $r'^2 \ge \cbar^2 + r^2$ by an elementary calculation. The absolute value of the component in the direction $b$ is at most $\sin\varphi$, and the squared length of $S(v_1 - v_2)$ is at least $1 - \lVert s' \rVert_2^2$ by Equation~\eqref{eq:gram}, which proves Equation~\eqref{eq:edge}.
\end{proof}

For small contributions, the right side of this inequality is too small.

\begin{proposition} \label{prop:small}
If all contributions $y_j$ are small, then $c \le c_q$.
\end{proposition}

\begin{proof}
Suppose that all contributions are small and that $c > c_q$. For every $j$, Lemma~\ref{lem:dichotomy} yields $\lvert y_j \rvert \le 1 - \gamma$, and Equation~\eqref{eq:square} implies that $(1 - \frac{1}{w^2})(\lvert x_j \rvert + \lvert y_j \rvert) < 2$. Since every vector in $\RR^2$ makes an angle of at most $\varphi$ with some normal vector, it follows that
\begin{align*}
\lVert s' \rVert_2 &\le \max_j\frac{\lvert y_j \rvert}{cw\cos\varphi} \le \frac{1 - \gamma}{w\cos\varphi} , \\
\lVert \delta \rVert_2 &\le \max_j\frac{\lvert x_j \rvert + \lvert y_j \rvert}{w\cos\varphi} \le \frac{2w}{(w^2 - 1)\cos\varphi} .
\end{align*}
For $q \ge 12$, these bounds and the lower bounds for $\gamma = \cbar\sqrt{w^2 - 1}$ in Lemma~\ref{lem:numbers} contradict the inequality in Lemma~\ref{lem:edge}.
\end{proof}

\subsection{Proof of Theorem \texorpdfstring{\ref*{thm:B}}{B}} \label{subsec:proofB}

In this subsection, we derive Theorem~\ref{thm:B} from the lower bound and the upper bounds in the three cases. The projection in Section~\ref{subsec:projection} requires that the direction $t$ of a position $(g, t)$ does not belong to $\RR^2$, and the other positions are treated by continuity.

\begin{proof}[Proof of Theorem~\ref{thm:B}]
By Proposition~\ref{prop:lower}, the Nieuwland constant of $P$ is at least $c_q$. For the other inequality, let $(g, t)$ be a position with $t \notin \RR^2$, and let $c$ be the value of the Nieuwland function of $P$ at this position. We claim that $c \le c_q$. Since $c_q > 1$ by Lemma~\ref{lem:formula}, we may assume that $c > 1$. By Lemma~\ref{lem:projection}, there are vectors $s, s', z' \in \RR^2$ and a $2 \times 2$ matrix $S$ that satisfy Equations~\eqref{eq:gram} and~\eqref{eq:planar}. Hence, the results of Sections~\ref{subsec:contributions} to~\ref{subsec:small} hold for $c$ and these objects. By Lemma~\ref{lem:dichotomy}, every contribution $y_j$ is either large or small. The claim follows from Proposition~\ref{prop:large} if all contributions are large, from Proposition~\ref{prop:both} if there are contributions of both kinds, and from Proposition~\ref{prop:small} if all contributions are small.

The positions $(g, t)$ with $t \notin \RR^2$ are dense in the set of all positions. Since the Nieuwland function is continuous, it is at most $c_q$ at every position, and it follows that $\cN(P) = c_q$.
\end{proof}

As stated at the beginning of this section, $c_q$ is also the largest number $c$ such that $P$ contains a rectangle with side lengths $cw$ and $c$. Such a rectangle for $c = c_q$ is provided by the proof of Proposition~\ref{prop:lower}, and by Lemma~\ref{lem:rectangle} and Theorem~\ref{thm:B}, there is none for $c > c_q$.

\section*{Acknowledgments}

Ziqing Xiang was supported by NSFC grants 12350710787 and 12471311. The authors would like to thank Liping Yuan for useful discussions on the Rupert property and Nieuwland constants.

\section*{AI disclosure}

The method for determining Nieuwland constants without convex hull calculations was developed by the first author while attending a talk by Liping Yuan on the Rupert property in March 2026, without AI involvement. The authors applied this method successfully to the octahedron shortly thereafter.

The results in Section~\ref{sec:cubes} and Section~\ref{sec:prisms} arose from recent collaboration with AI, building on the method developed above.

\end{document}